\documentclass[reqno]{amsart}
\usepackage[scale=0.75, centering, headheight=14pt]{geometry}
\usepackage[latin1]{inputenc}
\usepackage[T1]{fontenc}
\usepackage{lmodern}
\usepackage[english]{babel}

\usepackage{subcaption}

\usepackage{tikz}
\usetikzlibrary{patterns} 
\usetikzlibrary{decorations.pathmorphing}
\usetikzlibrary{arrows.meta, positioning}
               
\usepackage{amsmath,amssymb,amsfonts,amsthm}
\usepackage{mathtools,accents}
\usepackage{xfrac}
\usepackage{aliascnt}
\usepackage{booktabs} 
\usepackage{array} 

\usepackage{verbatim} 

\usepackage{mathrsfs, dsfont}
\usepackage{dirtytalk}
\usepackage{esint}
\usepackage{graphics,color}
\usepackage{enumerate}
\usepackage{centernot}
\usepackage{bbm}

\usepackage{microtype}
\usepackage{paralist} 
\usepackage{cases}
\usepackage[initials, alphabetic]{amsrefs}
\allowdisplaybreaks

\usepackage{braket}
\usepackage{bm}

\usepackage[citecolor=blue,colorlinks]{hyperref}
\addto\extrasenglish{}

\usepackage{xcolor}
\usepackage{indentfirst}

\usepackage{stmaryrd}

\renewcommand\labelenumi{(\roman{enumi})}
\renewcommand\theenumi\labelenumi

\newtheorem{theorem}{\bf Theorem}[section]
\newtheorem{remark}[theorem]{\bf{Remark}}
\newtheorem{definition}[theorem]{\bf Definition}
\newtheorem{assumption}[theorem]{\bf Assumption}
\newtheorem{lemma}[theorem]{\bf Lemma}
\newtheorem{proposition}[theorem]{\bf Proposition}

\newtheorem*{theorem*}{Theorem}
\newtheorem*{proposition*}{Proposition}

\newcommand{\e}{{\rm e}}
\newcommand{\eps}{\varepsilon}
\newcommand{\R}{\mathbb R}
\newcommand{\N}{\mathbb N}

\newcommand{\Z}{\mathbb Z}

\newcommand{\T}{\mathbb T}
\newcommand{\SumLya}{\lambda^+}

\newcommand{\diam}{\operatorname{diam}}

\newcommand{\divergence}{\operatorname{div}}

\newcommand{\sym}{\operatorname{sym}}

\newcommand{\id}{\operatorname{id}}
\newcommand{\BV}{\operatorname{BV}}
\newcommand{\Leb}{\mathcal{L}}

\newcommand{\Borel}{\mathcal{B}}
\newcommand{\Haus}{\mathcal{H}}

\newcommand{\metric}{\mathsf{d}}
\DeclareMathOperator{\loc}{loc}

\DeclareMathOperator{\ap}{ap}
\newcommand{\apD}{\ap\nabla}

\DeclareMathOperator{\GL}{GL}

\DeclareMathOperator{\spn}{span}

\allowdisplaybreaks
\numberwithin{equation}{section}

\title[Pesin's entropy formula for non-smooth maps and flows]{Pesin's entropy formula for non-smooth maps and flows}

\author[Elia Bru\'e]{Elia Bru\'e}
\address{Bocconi University, Department of Decision Sciences, Via Sarfatti 25, 20136 Milano, Italy}
\email{elia.brue@unibocconi.it}

\author[Maria Colombo]{Maria Colombo}
\address{Institute of Mathematics, EPFL, Station 8, 1015 Lausanne, Switzerland}
\email{maria.colombo@epfl.ch}

\author[Carl J. P. Johansson]{Carl Johan Peter Johansson}
\address{Institute of Mathematics, EPFL, Station 8, 1015 Lausanne, Switzerland}
\email{carl.johansson@epfl.ch}

\begin{document}

\begin{abstract}
 We study a class of non-smooth systems which includes Lagrangian flows of Sobolev velocity fields and systems with singularities from the literature. We prove Pesin's entropy formula for such systems, relating metric entropy to Lyapunov exponents. Our proof follows Ma\~{n}\'{e}'s method avoiding Pesin theory, which is unknown in our full class of systems.
\end{abstract}

\maketitle

\tableofcontents

\section{Introduction}

The purpose of this paper is to study Pesin's entropy formula in the context of non-smooth maps and flows generated by Sobolev velocity fields. It has been known since the foundational works \cite{DPL89,A04} that the ODE problem
\begin{equation}
\begin{cases}
    \frac{d}{dt} X_t(x) = b(t,X_t(x)), \\
    X_0(x) = x,
\end{cases}
\tag{ODE}
\end{equation}
associated with a Sobolev or BV velocity field $b(t,x)$ with bounded divergence is well posed in the sense of {\it Regular Lagrangian flows}. Namely, it admits a unique flow map $X(t,x)$ satisfying a uniform compressibility condition; see Section~\ref{subsec:Flows}. The study of Regular Lagrangian flows has attracted considerable attention in recent years \cite{GCCDL08,LADT14,DBPEJ18, LAMCAF17, SBPB20, EBDS20}. It has been realized that such flows may be very singular, in the sense that they need not belong to any fractional Sobolev space \cite{GAGCAM19,GAGCAM19b,PEJ16}. On the other hand, when the velocity field is $W^{1,p}$ for $p>1$, various weak differentiability and propagation-of-regularity results have been established \cite{CLBPLL04,LAMLSM05,SBNDN22,SBPB20,GCCDL08}.

Building on some of these ideas, in our previous work \cite{EBMCCJ25} we showed that Lyapunov exponents associated with flows of incompressible time-periodic $W^{1,1}$ velocity fields can be constructed. We then proved that these Lyapunov exponents are sensitive enough to capture dynamical information, as demonstrated by the validity of Ruelle's inequality \cite{DR78} for incompressible time-periodic $W^{1,p}$ velocity fields with $p>1$. 

Similarly to the classical setting of diffeomorphisms, where Ruelle's inequality can be strengthened to Pesin's formula when the diffeomorphism is of class $C^{1+\eps}$ with absolutely continuous invariant measure, the first result of this paper proves that Pesin's formula holds for flows associated with time-periodic $W^{1+\eps,1}$ velocity fields.

\begin{theorem}[Pesin's entropy formula]\label{thm:PesinRLF}
Let $X_t$ be the Regular Lagrangian flow associated with a $1$-periodic, incompressible velocity field $b \in L^1_{\mathrm{loc}}(\mathbb{R}_+; W^{1+\theta,1}(\mathbb{T}^d; \mathbb{R}^d))$ with $\theta \in (0,1)$.  Then
\begin{equation}
	h_{\mathcal{L}^d}(X_1) = \int_{\mathbb{T}^d} \sum_{i=1}^{k(x)} \lambda_i^+(x)\, m_i(x) \, dx,
\end{equation}
where $\lambda_i^+(x) := \max\{\lambda_i(x), 0\}$ are the positive parts of the Lyapunov exponents and $m_i(x)$ their multiplicities.
\end{theorem}

We refer the reader to Section~\ref{subsec:Flows} for background on Regular Lagrangian flows and to Theorem~\ref{thm:LyapunovFirst} for the notion of Lyapunov exponents in this framework.

The incompressibility assumption $\operatorname{div} b=0$ in Theorem~\ref{thm:PesinRLF} is not essential, and is mainly motivated by the framework of incompressible fluid mechanics, which has been one of the main motivations for the development and study of flows associated with rough velocity fields. Beyond the incompressible case, one can also treat flows preserving measures satisfying \eqref{Hp:measure}; see Section~\ref{subsec:InvariantMeasures}.

The choice of the torus as the domain is dictated by clarity of presentation and simplicity. With some technical effort, Theorem~\ref{thm:PesinRLF} can be generalized to the setting of compact manifolds. We also believe that it should be possible to include certain classes of singular metric measure spaces \cite{LADT14,EBDS20}. This extension may be interesting for applications to billiard-type systems \cite{AKJMSFLFP86, CL95, NC99, NCRM06, VBMFDCL18, VBMFD20}.

\subsection{Flow estimates and singular maps}

Our approach to Theorem~\ref{thm:PesinRLF} is based on the combination of two ingredients that we believe to be of independent interest:
\begin{enumerate}
    \item We prove new higher-differentiability Lusin-type estimates for flow maps associated with $W^{1+\theta,1}$ velocity fields, generalizing the classical Lusin--Lipschitz regularity of \cite{GCCDL08}. \label{item:TwoIngredientsItemOne}

    \item We introduce a non-smooth class of measure-preserving dynamical systems which includes our flows and for which Pesin's formula holds. \label{item:TwoIngredientsItemTwo}
\end{enumerate}

We elaborate further on the second point, while referring to Section~\ref{subsec:Flows} for the details of the differentiability estimates in~\ref{item:TwoIngredientsItemOne}. We consider a Borel probability measure $\mu$ on the $d$-dimensional torus satisfying
\begin{equation}\label{Hp:measure}
   C^{-1} \Leb^d \leq \mu \leq C \Leb^d,
\end{equation}
for some $C>1$.
We consider invertible measure-preserving maps $T \colon \mathbb{T}^d \to \mathbb{T}^d$, namely measurable maps such that 
there exists $T^{-1} \colon \T^d \to \T^d$ measurable and $T \circ T^{-1} = T^{-1} \circ T = \id$ $\mu$-a.e. and
\begin{equation}
    \mu(T^{-1}(A)) = \mu(A),
    \quad \text{for every Borel set $A \subset \mathbb{T}^d$.}
\end{equation}
Our working assumptions are the following.

\begin{assumption}[Lusin--Whitney $C^{1,\theta}$ regularity]\label{assump:LusinLipPlusLusinHolder}
There exist $\theta\in(0,1)$, $p>1$, and a non-negative function $g\in L^p(\mathbb{T}^d,\mu)$ such that the following properties hold.

\begin{enumerate}
    \item \label{item:AssumpLusinLipPlusLusinHoldeItemTwo}
    For every $x,y\in\mathbb{T}^d$,
    \begin{equation}\label{eq:LusinLipschitzInequalityInAssumption}
        \metric(T(x),T(y)) \leq \e^{g(x)+g(y)}\metric(x,y).
    \end{equation}

    \item \label{item:AssumpLusinLipPlusLusinHoldeItemThree}
    The map $T$ is approximately differentiable at $\mu$-almost every point (see Subsection~\ref{subsec:ApDiffLyapunovExps}). Moreover, after fixing a pointwise representative of $\apD T$, for every $x,y\in\mathbb{T}^d$, one has
    \begin{equation}\label{eq:LusinWhitneyDerivative}
        |\apD T(x)-\apD T(y)| \leq \e^{g(x)+g(y)} \metric(x,y)^\theta
    \end{equation}
    and 
    \begin{equation}\label{eq:LusinWhitneyRemainder}
        \metric \big( T(y), T(x)+\apD T(x)(y-x) \big) \leq \e^{g(x)+g(y)} \metric(x,y)^{1+\theta} \quad \text{if $\metric(x,y) < 1/2$}.
    \end{equation}
\end{enumerate}
We also use the convention that $g(x) = + \infty$ at points where $\apD T(x)$ is not defined.
\end{assumption}

\begin{remark}\label{remark:technical_intro}
We identify the flat torus with the quotient $\mathbb{T}^d=\mathbb{R}^d/\mathbb{Z}^d$, and denote by $\metric$ the corresponding quotient distance. If $\metric(x,y)<1/2$, then $y-x\in\mathbb{R}^d$ denotes the unique minimizing displacement from $x$ to $y$.
With this convention, the expression $T(x)+\apD T(x)(y-x)$ is understood as an element of $\mathbb{T}^d$, obtained by projection modulo $\mathbb{Z}^d$.
\end{remark}

Notice that the map $T$ may be nowhere differentiable in the classical sense. However, by \eqref{eq:LusinLipschitzInequalityInAssumption}, $T$ is Lipschitz on every sublevel set of $g$. Therefore, one can associate with $T$ an approximate gradient $\apD T$ at almost every point, in the sense of Subsection~\ref{subsec:ApDiffLyapunovExps}.

Condition~\ref{item:AssumpLusinLipPlusLusinHoldeItemThree} strengthens this differentiability information. It requires the approximate gradient to be H\"older continuous on the sublevel sets of $g$, with quantitative constants depending on the values of $g$ at the endpoints. It also requires $T$ to be quantitatively approximated by its first-order expansion, with a remainder of order $1+\theta$.

These assumptions are quite general. In particular, they include flows associated with $W^{1+\theta,1}$ velocity fields; see Section~\ref{subsec:Flows}. Therefore, the result below implies Theorem~\ref{thm:PesinRLF}.

\begin{theorem}[Pesin's entropy formula: maps]\label{thm:PesinGeneral}
Let $T \colon \mathbb{T}^d \to \mathbb{T}^d$ preserve a measure $\mu$ satisfying \eqref{Hp:measure} and $T$ be $\mu$-a.e. invertible. If Assumption~\ref{assump:LusinLipPlusLusinHolder} holds, then
\begin{equation}\label{eq:RuelleGeneralFormulaInTheorem}
  h_{\mu}(T)
  =
  \int_{\mathbb{T}^d}
  \sum_{i=1}^{k(x)} \lambda_i^+(x) m_i(x) \, d\mu(x).
\end{equation}
\end{theorem}

If $T$ satisfies only condition~\ref{item:AssumpLusinLipPlusLusinHoldeItemTwo}, then Ruelle's inequality holds, as proved in \cite[Theorem~5.2]{EBMCCJ25}. The additional condition~\ref{item:AssumpLusinLipPlusLusinHoldeItemThree} replaces the classical $C^{1+\eps}$ assumption, which is typically used to strengthen Ruelle's inequality to Pesin's identity; see \cite{YBP77,RM81}.

The original proof of Pesin's entropy formula \cite{YBP77} for $C^{1 + \eps}$ diffeomorphisms relies on Pesin theory, that is stable and unstable manifolds of non-uniformly hyperbolic systems.
In our setting, it is possible that suitable weak versions of stable and unstable manifolds could be developed. This is a direction we plan to pursue in the future.
An alternative proof of the formula was discovered by Ma{\~n}{\'e} which avoids Pesin theory \cite{RM81}; our proof follows this strategy. Extensions and adaptations of Pesin's entropy formula have been obtained in systems with singularities in \cite{AKJMSFLFP86} and this remains a very active field of study \cite{NC97, LSY98, JFTJNJ20, JADM23, JAEO25}.  We stress that our Theorem~\ref{thm:PesinGeneral} allows us to treat the class of maps in \cite{AKJMSFLFP86}, under the additional assumption that $C(\mu)^{-1} \Leb^d \leq \mu \leq C(\mu) \Leb^d$. 
It is worth noting that the authors of \cite{AKJMSFLFP86} state that
\say{It seems that Ma\~{n}\'{e}'s method can be applied to [their] case}.
Our main statement for general maps, Theorem~\ref{thm:PesinGeneral}, validates this observation for much more general singular maps.

Finally, we remark that Pesin's entropy formula has been studied for more singular measures. Indeed, Sinai, Ruelle and Bowen introduced what are now called SRB measures, which in particular have conditional distributions along unstable manifolds that are absolutely continuous \cite{YGS76,DR04,RB08,AKBH95}. For such measures, Pesin's formula holds. Moreover, for $C^2$ diffeomorphisms, Ledrappier and Young \cite{FLLSY85, FLLSY85-2} proved a refined entropy formula from which one deduces that Pesin's formula holds if and only if the measure has absolutely continuous conditional measures along unstable manifolds. 

\subsection{Connections with existing literature}

The study of ergodic-theoretic properties of singular maps, and in particular of flows generated by singular velocity fields, is motivated by several different questions. Our starting point in the previous work~\cite{EBMCCJ25} was the connection with mixing, and in particular with lower bounds on mixing efficiency related to Bressan's mixing conjecture~\cite{AB03}. There, we introduced Lyapunov exponents for flows of Sobolev velocity fields and showed that the average of the top Lyapunov exponent provides an asymptotic lower bound on mixing efficiency. For related literature on mixing, we refer the reader to~\cite{GIAKXX14,FL18,JBABSPS21, WC23, ABMCZRG23,SBMZ22,DDAKFRH24,TEKLJM25,LHARS25} and the references therein.

We also refer to~\cite{TMEAZ19,SBMZ22,MZ22,TEKLJM25} for other works in which an ergodic-theoretic approach has been employed in connection with mixing for singular velocity fields.

Beyond Bressan's conjecture, singular flows play a central role in the mathematical theory of turbulence. Certain ubiquitous phenomena, such as anomalous dissipation, can occur only in low-regularity regimes. Recently, there has been substantial effort to produce examples and new constructions in this direction \cite{TDDTMEIGIJ22, EBCDL23, MCGCMS23, SAVV25, JBLSBW23, EBMCGCCDLMS24, TMEKL24, CJMS26, CJMS26b, EHCKR25, MBDWBCDLSM26, JBLSBW26}.

From another perspective, maps with singularities, such as billiard maps, have been extensively studied and are closely related to statistical mechanics; see, for instance, \cite{AKJMSFLFP86,CL95,NC99,NCRM06,VBMFDCL18,VBMFD20,EAYLMP24} and the references therein. In particular, in the book~\cite{AKJMSFLFP86}, Katok, Strelcyn, Ledrappier, and Przytycki prove Pesin's formula for a class of maps with singularities, using the invariant manifold theory developed there. Under the additional assumption
\begin{equation}
    C^{-1}\Leb^d \leq \mu \leq C\Leb^d,\quad C>1
\end{equation}
our assumptions are sufficient to cover the class of maps considered in~\cite{AKJMSFLFP86}. We refer to Appendix~\ref{appendix} for a precise comparison and a detailed statement.

\subsection*{Acknowledgments} 
EB is supported by the ERC project MIND, Grant Agreement No.~101219635. Part of this work was carried out while EB was a von Neumann Fellow at the Institute for Advanced Study, whose excellent working conditions and support he gratefully acknowledges. This material is based upon work supported by the National Science Foundation under Grant No.~DMS-2424441.

MC and CJ were supported by the Swiss State Secretariat for Education, Research and Innovation (SERI) under contract number MB22.00034 through the project TENSE.

\subsection*{AI use disclosure}
This paper was written by the authors  and was not generated by artificial intelligence. ChatGPT 5.6 and ChatGPT 6 were used to check for typos and inconsistencies and to assist the authors in checking the correctness of mathematical calculations and results. 
All mathematical ideas and conclusions are those of the authors, who take full responsibility for the contents of the paper.

\section{Flows of Sobolev velocity fields}\label{subsec:Flows}

We consider a velocity field on the $d$-dimensional torus satisfying
\begin{equation}
    b \in L^1_{\mathrm{loc}}\bigl(\mathbb{R}_+; W^{1+\theta,1}(\mathbb{T}^d;\mathbb{R}^d)\bigr),
    \qquad \theta>0,
\end{equation}
which is periodic in time, namely
\begin{equation}
    b(t,x)=b(t+1,x)
    \qquad
    \text{ for a.e. } (t,x)\in \mathbb{R}_+\times \mathbb{T}^d.
\end{equation}
We additionally assume the uniform bound
\begin{equation}\label{eq:div_bound}
    \operatorname{div} b \in L^1_{\mathrm{loc}}\bigl(\mathbb{R}_+;L^\infty(\mathbb{T}^d)\bigr).
\end{equation}
In this framework, the foundational results of \cite{DPL89,A04} guarantee the well-posedness of Regular Lagrangian flows. More precisely, for every $T>0$ there exists a unique map $X \colon [0,T]\times \mathbb{T}^d \to \mathbb{T}^d$ such that
\begin{equation}\label{eq:RLF}
\begin{cases}
    \dfrac{d}{dt} X_t(x) = b(t,X_t(x)), \\
    X_0(x)=x, \\
    (X_t)_{\#}\mathcal{L}^d \leq L\,\mathcal{L}^d,
\end{cases}
\tag{RLF}
\end{equation}
for $\mathcal{L}^d$-almost every $x\in \mathbb{T}^d$ and a.e. $t\in[0,T]$. Here $L>0$ is a constant depending only on $T$ and on the bound on $\operatorname{div} b$.

The first two conditions in \eqref{eq:RLF} amount to imposing the classical ODE relation for almost every initial datum. The last condition is the bounded-compression condition: it prevents the flow from concentrating Lebesgue measure too much. This condition plays the role of a selection principle. Among all possible ways of bundling together trajectories, one selects those satisfying the bounded-compression condition. This additional requirement ensures uniqueness, even though individual trajectories driven by Sobolev velocity fields may be non-unique~\cite{BCDL2021,AK23}.

\begin{remark}
    If the velocity field is divergence free, namely $\operatorname{div} b=0$, then the bounded-compression condition in the definition of Regular Lagrangian flow can be strengthened to
    \begin{equation}
        (X_t)_{\#}\mathcal{L}^d = \mathcal{L}^d,
    \end{equation}
    and hence the Lebesgue measure is preserved by the flow.
\end{remark}

\begin{remark}
    By time periodicity and uniqueness of Regular Lagrangian flows, the time-$n$ flow map coincides with the $n$-fold iterate of the time-one flow map $\mathcal{L}^d$-almost everywhere.
\end{remark}

The main result of this section is the following higher-differentiability estimate. Here and throughout the paper, we use the notation $C(\ast)$ to denote a constant depending only on the parameters $\ast$; its value may change from line to line. Throughout the manuscript, we work with objects defined up to modification on null sets. We make this explicit in the statements of results and leave the corresponding almost-everywhere qualifications implicit in the proofs.

\begin{theorem}[Flow estimates]\label{thm:flow_est}
Let $\theta \in (0,1)$, and let
\begin{equation}
    b \in L^1_{\loc}\big( [0,T] ; W^{1+\theta,1}(\T^d;\R^d) \big)
\end{equation}
be a velocity field satisfying the divergence bound \eqref{eq:div_bound} with $\| \divergence b \|_{L^1([0,T]; L^\infty)} \leq L$. Then, for every $0<\theta'<\theta$, there exist $p=p(\theta,\theta',d)>1$ and a non-negative function $g \in L^p(\T^d)$ satisfying
\begin{equation}\label{eq:EstimateOnGInFlowEstThm}
    \|g\|_{L^p(\T^d)} \leq C(d,\theta,\theta',T,L) \left( 1 +  \|\nabla b\|_{L^1([0,T];W^{\theta,1}(\T^d;\R^{d\times d}))} \right)
\end{equation}
such that the following properties hold, up to null sets.

\begin{enumerate}
    \item For every $x,y\in \T^d$ and every $t\in[0,T]$, \label{item:LusinLipFlowsInTheorem}
    \begin{equation}\label{eq:LusinLipflows}
        \metric(x,y) \e^{-g(x)-g(y)} \leq \metric(X_t(x),X_t(y)) 
        \leq \e^{g(x)+g(y)}\metric(x,y).
    \end{equation}

    \item For every $x,y\in \T^d$ and every $t\in[0,T]$, \label{item:LusinWhitneyFlowsInTheorem}
    \begin{equation}\label{eq:EquationLusinHolderFlows}
        |\apD X_t(x)-\apD X_t(y)| \leq \e^{g(x)+g(y)}\metric(x,y)^{\theta'}.
    \end{equation}
    Moreover, for every $x,y\in \T^d$ with $\metric(x,y)<1/2$ and every $t\in[0,T]$,
    \begin{equation}\label{eq:EquationLusinHolderFlowsPropertyTwo}
        \metric \big( X_t(y), X_t(x)+\apD X_t(x)(y-x) \big)
        \leq
        \e^{g(x)+g(y)}\metric(x,y)^{1+\theta'}.
    \end{equation}
\end{enumerate}
Here $X$ denotes the Regular Lagrangian flow generated by $b$. 
\end{theorem}

In particular, the time-one flow map $X_1$ satisfies Assumption~\ref{assump:LusinLipPlusLusinHolder} for some exponents $\theta'<\theta$, $p>1$.

\begin{remark}
In \eqref{eq:EquationLusinHolderFlowsPropertyTwo}, whenever $\metric(x,y)<1/2$, the vector $y-x\in\R^d$ denotes the unique minimizing displacement from $x$ to $y$ on $\T^d=\R^d/\Z^d$. The expression $X_t(x)+\apD X_t(x)(y-x)$
is understood as the corresponding point of $\T^d$ obtained by projection modulo $\Z^d$. Compare with Remark \ref{remark:technical_intro}.
\end{remark}

\begin{remark}
    We work with a fixed pointwise representative of $g$, which is allowed to take the value $+\infty$. With this convention, conditions~\ref{item:LusinLipFlowsInTheorem} and~\ref{item:LusinWhitneyFlowsInTheorem} hold for every pair of points $x,y$, with the understanding that $g(x)=+\infty$ whenever $\apD X_t(x)$ is not defined. The same convention applies to conditions~\ref{item:AssumpLusinLipPlusLusinHoldeItemTwo} and~\ref{item:AssumpLusinLipPlusLusinHoldeItemThree} in Assumption~\ref{assump:LusinLipPlusLusinHolder}.
\end{remark}

\subsection{Proof of Theorem~\ref{thm:flow_est}}

Fix $0<\theta'<\theta$. By Sobolev embedding, there exists $p=p(\theta,\theta',d)>1$ such that
\begin{equation}\label{eq:sob_est}
    \|\nabla b\|_{L^1([0,T];W^{\theta',p}(\T^d;\R^{d\times d}))} \leq C(d,\theta,\theta^\prime,T,L) \| \nabla b\|_{L^1([0,T];W^{\theta,1}(\T^d;\R^{d \times d}))}.
\end{equation}

The first estimate in Theorem~\ref{thm:flow_est} was established in~\cite{GCCDL08} using a slightly different formalism. We refer the reader to~\cite[Proposition~2.9]{EBQHN21} for a proof in the form needed here. For this estimate, the function $g$ can be written explicitly in terms of the Hardy--Littlewood maximal function of the gradient, namely
\begin{equation}
    g(x)
    :=
    C(d, L)\int_0^T M|\nabla b|(s,X_s(x))\,ds,
    \qquad x\in \T^d.
\end{equation}
The $L^p$ bound on $g$ follows from the $L^p$ boundedness of the Hardy--Littlewood maximal operator, the bounded-compression property of the flow, and the estimate~\eqref{eq:sob_est}.

\medskip

We now prove the second estimate. We rely on the following lemma, which is a consequence of~\cite[Proposition~3.2]{HBJYC94}. We state it for time-independent vector fields, since it will be applied time by time.

\begin{lemma}\label{lemma:LusinHolderWhitney}
Let $\theta \in (0,1)$, $p\in(1,\infty]$, and let
\begin{equation}
    b \in W^{1+\theta,p}(\T^d;\R^d).
\end{equation}
Then there exists a non-negative function $g \in L^p(\T^d)$ such that
\begin{equation}
    \|g\|_{L^p(\T^d)} \leq C(d,p,\theta) \|\nabla b\|_{W^{\theta,p}(\T^d;\R^{d\times d})},
\end{equation}
and for all $x,y \in \T^d$, up to null sets 
\begin{align}\label{eq:LusinHolderForFracSobolevOne}
    |\nabla b(x)-\nabla b(y)|
    &\leq \big( g(x)+g(y) \big)\metric(x,y)^\theta;\\
    \label{eq:LusinHolderForFracSobolevTwo}
    | b(y) - b(x) - \nabla b(x)(y-x) |
    &\leq \big( g(x)+g(y) \big) \metric(x,y)^{1+\theta}
    \quad \text{ if $\metric(x,y) < 1/2$}.
\end{align}
\end{lemma}

\begin{proof}
By \cite[Proposition~3.2]{HBJYC94}, there exists $h \in L^p(\T^d)$ with $\| h \|_{L^p(\T^d)} \leq C(d,p,\theta) \|\nabla b\|_{W^{\theta,p}(\T^d;\R^{d\times d})}$ such that
\begin{equation}\label{eq:LusinHolderForFracSobolevOneWithH}
 |\nabla b(x)-\nabla b(y)| \leq \big( h(x)+h(y) \big) \metric(x,y)^\theta \qquad \forall x,y \in \T^d.
\end{equation}
At the end of the proof, we will take $g = C(d)(h+Mh)$ which implies \eqref{eq:LusinHolderForFracSobolevOne}.
To prove \eqref{eq:LusinHolderForFracSobolevTwo}, we combine \eqref{eq:LusinHolderForFracSobolevOneWithH} with the strategy of \cite[Lemma 3.1]{PEJ10} which we sketch below. 
 Since $\metric(x,y) < 1 / 2$, up to composing with appropriate charts, we may assume $x = (- \alpha, 0 , \ldots, 0)$ and $y = -x$ with $\alpha \in (0, 1/4)$.
 For all $r \in B_{1/4}^{d-1}(0)$ (the $(d-1)$-dimensional ball of radius $1/4$), consider the paths $\gamma_r \colon [0,1] \to \T^d$ defined by
 \begin{equation}
  \gamma_r(t) = (- \alpha + 2 \alpha t, \min(t,1-t) \alpha r).
 \end{equation}
 Then
 \begin{equation}
  b(y) - b(x) = \int_0^1 \nabla b ( \gamma_r(t) ) \dot{\gamma}_r(t) \, dt \quad \text{for a.e. $r$}
 \end{equation}
 so that for a.e. $r$, we obtain by \eqref{eq:LusinHolderForFracSobolevOneWithH}
 \begin{align*}
  | b(y) - b(x) - \nabla b (x) (y-x) | \leq \int_0^1 |\nabla b (\gamma_r(t)) - \nabla b (x)| |\dot{\gamma}_r(t)| \, dt \leq C \alpha^{1 + \theta} \int_0^1 (h(\gamma_r(t)) + h(x)) \, dt
 \end{align*}
 where we also used that $\metric(\gamma_r(t) , x) \leq C \alpha$ for all $t \in [0,1]$.
 Integrating $r$ over $B_{1/4}^{d-1}(0)$, we get
 \begin{equation}\label{eq:LusinHolderForFracSobolevTwoFirstEstimate}
  | b(y) - b(x) - \nabla b (x) (y-x) | \leq C(d) \alpha^{1 + \theta} \left( h(x) + \int_0^{1/2} \int_{B_{1/4}^{d-1}} h(\gamma_r(t)) \, dr dt + \int_{1/2}^1 \int_{B_{1/4}^{d-1}} h(\gamma_r(t)) \, dr dt \right).
 \end{equation}
 The second addend in the parenthesis is estimated by
 \begin{align*}
  \int_0^{1/2} \int_{B_{1/4}^{d-1}} h(- \alpha + 2 \alpha t, \alpha t r) \, dr dt \leq \frac{C(d)}{\alpha} \int_0^{\alpha} \int_{B_{s/2}^{d-1}} \dfrac{h(- \alpha + s, \tilde{r})}{s^{d-1}} \, d \tilde{r} d s \leq \frac{C(d)}{\alpha}  \int_{B_{\metric(x,y)}(x)} \dfrac{h(z)}{\metric(x,z)^{d-1}} \, dz
 \end{align*}
 where we used the change of variables $(s,\tilde{r}) = (2 \alpha t, \alpha t r)$ in the first inequality.
 Finally, this is estimated by decomposing $B_{\metric(x,y)}(x)$ into dyadic annuli $B_{2^{-j} \metric(x,y)}(x) \setminus B_{2^{-j-1} \metric(x,y)}(x)$ so that (as in \cite[Proof of Lemma 3.2]{PEJ10})
 \begin{equation}
  \int_{B_{\metric(x,y)}(x)} \dfrac{h(z)}{\metric(x,z)^{d-1}} \, dz \leq C(d) \metric(x,y) M h (x) \quad \Rightarrow \quad \int_0^{1/2} \int_{B_{1/4}^{d-1}} h(\gamma_r(t)) \, dr dt \leq C(d) M h(x)
 \end{equation}
 since $2 \alpha = \metric(x,y)$.
 Similarly, the last addend in the parenthesis of \eqref{eq:LusinHolderForFracSobolevTwoFirstEstimate} is estimated by $C(d) M h (y)$.
 Thus, due to $L^p$ boundedness of the maximal operator, we get \eqref{eq:LusinHolderForFracSobolevTwo} by taking $g = C(d)(h+Mh)$.
\end{proof}

We now turn to the proof of~\ref{item:LusinWhitneyFlowsInTheorem} in Theorem~\ref{thm:flow_est}. 
For a.e. $x\in\T^d$, the map
\begin{equation}
    t \mapsto \apD X_t(x)
\end{equation}
solves
\begin{equation}\label{eq:ODEForApproxGradient}
    \apD X_t(x) = \id + \int_0^t \nabla b(s,X_s(x)) \apD X_s(x)\,ds.
\end{equation}
In the smooth setting, this follows immediately by differentiating \eqref{eq:RLF}. In the non-smooth setting of Sobolev vector fields, the corresponding result was established in \cite{CLBPLL04,SBNDN22}. Therefore,
\begin{align}
\begin{split}\label{eq:GradientEstimateRLF}
    \apD X_t(x)-\apD X_t(y) &= \int_0^t \nabla b(s,X_s(x)) \big( \apD X_s(x)-\apD X_s(y) \big)\, ds \\
    &\quad + \int_0^t \big( \nabla b(s,X_s(x))-\nabla b(s,X_s(y)) \big) \apD X_s(y)\,ds.
\end{split}
\end{align}

By Lemma~\ref{lemma:LusinHolderWhitney}, applied for a.e. time $s \in [0,T]$, there exists a non-negative function
\begin{equation}
    g_1 \in L^1 \big( [0,T];L^p(\T^d) \big)
\end{equation}
such that
\begin{equation}
    \| g_1 \|_{L^1([0,T];L^p(\T^d))} \leq C(d,p,\theta') \|\nabla b\|_{L^1([0,T];W^{\theta',p}(\T^d;\R^{d\times d}))}
\end{equation}
and
\begin{equation}
    |\nabla b(s,x)-\nabla b(s,y)| \leq \big(g_1(s,x)+g_1(s,y)\big) \metric(x,y)^{\theta'}
\end{equation}
for every $x,y\in\T^d$ and a.e. $s\in[0,T]$. Hence,
\begin{equation}\label{eq:LusinHolderAlongFlowOne}
    |\nabla b(s,X_s(x))-\nabla b(s,X_s(y))| \leq \big(g_1(s,X_s(x))+g_1(s,X_s(y))\big) \metric(X_s(x),X_s(y))^{\theta'}.
\end{equation}

By the Lusin--Lipschitz estimate \eqref{eq:LusinLipflows}, there exists a non-negative function $g_2\in L^p(\T^d)$ such that
\begin{equation}
    \|g_2\|_{L^p(\T^d)} \leq C(d, p, L) \|\nabla b\|_{L^1([0,T];L^p(\T^d;\R^{d\times d}))}
\end{equation}
and
\begin{equation}\label{eq:LusinLipPropertyInLusinHolderProof}
    \metric(X_t(x),X_t(y)) \leq \e^{g_2(x)+g_2(y)}\metric(x,y) \qquad \forall t \in [0,T] ,\ \forall x,y \in \T^d.
\end{equation}
Combining this estimate with \eqref{eq:LusinHolderAlongFlowOne}, we obtain
\begin{equation}\label{eq:IncrementOfGradientsEvaluatedInFlows}
    |\nabla b(s,X_s(x)) - \nabla b(s,X_s(y))| \leq \big(g_1(s,X_s(x))+g_1(s,X_s(y))\big) \e^{g_2(x)+g_2(y)} \metric(x,y)^{\theta'}.
\end{equation}

Moreover, by \eqref{eq:ODEForApproxGradient} and Gr\"onwall's lemma,
\begin{equation}\label{eq:ApproxGradientBoundInsideDifferentiabilityProposition}
    |\apD X_s(x)| \leq \exp \left( \int_0^s |\nabla b(\tau,X_\tau(x))| \,d\tau \right).
\end{equation}
Using this estimate and \eqref{eq:IncrementOfGradientsEvaluatedInFlows} in \eqref{eq:GradientEstimateRLF}, we get
\begin{align}
\begin{split}
    |\apD X_t(x)-\apD X_t(y)| &\leq \int_0^t |\nabla b(s,X_s(x))| |\apD X_s(x)-\apD X_s(y)| \,ds \\
    &\quad + \metric(x,y)^{\theta'} e^{g_2(x)+g_2(y)} \exp\left( \int_0^t |\nabla b(\tau,X_\tau(y))| \, d\tau \right) \\
    &\qquad\qquad \times \int_0^t \big( g_1(s,X_s(x))+g_1(s,X_s(y)) \big) \,ds.
\end{split}
\end{align}
A further application of Gr\"onwall's lemma yields
\begin{align}
\begin{split}
    |\apD X_t(x)-\apD X_t(y)| &\leq \metric(x,y)^{\theta'} \e^{g_2(x)+g_2(y)} \int_0^t \big(g_1(s,X_s(x))+g_1(s,X_s(y))\big) \,ds \\
    &\quad \times \exp \left( \int_0^t |\nabla b(s,X_s(x))| \,ds + \int_0^t |\nabla b(s,X_s(y))| \,ds \right).
\end{split}
\end{align}

Therefore, setting
\begin{equation}
    g(x) := C(d, p, \theta') \left( g_2(x) + \int_0^T g_1(s,X_s(x))\,ds + \int_0^T |\nabla b(s,X_s(x))|\,ds \right),
\end{equation}
with the constant chosen sufficiently large, gives
\begin{equation}
    |\apD X_t(x)-\apD X_t(y)| \leq \e^{g(x)+g(y)}\metric(x,y)^{\theta'} \qquad \forall x,y\in\T^d,\ \forall t\in[0,T].
\end{equation}
Finally, the bounded-compression property of the flow gives
\begin{equation}
    \| g \|_{L^p(\T^d)} \leq C(d,p,\theta',T,L) \|\nabla b\|_{L^1([0,T];W^{\theta',p}(\T^d;\R^{d\times d}))}.
\end{equation}
This proves~\eqref{eq:EquationLusinHolderFlows}.
By Lemma~\ref{lemma:LusinHolderWhitney} applied for a.e. time $s \in [0,T]$ there exists a non-negative function $g_3 \in L^1([0,T]; L^p(\T^d))$ such that 
\begin{equation}
 \| g_3 \|_{L^1([0,T];L^p(\T^d))}
    \leq
    C(d,p,\theta')
    \|\nabla b\|_{L^1([0,T];W^{\theta',p}(\T^d;\R^{d\times d}))}
\end{equation}
and for all $x,y \in \T^d$, with $\metric(x,y) < 1 / 2$
\begin{equation}\label{eq:LusinHolderForSobolevFct}
 |b(s,y) - b(s,x) - \nabla b(s,x) (y-x)| \leq (g_3(s,x) + g_3(s,y)) \metric(x,y)^{1 + \theta^{\prime}}.
\end{equation}
 Assume $\metric(x,y) < \frac{1}{4} \exp ( -g_2(x) - g_2(y) - \int_0^T |\nabla b(s,X_s(x))| \, ds)$ so that by \eqref{eq:LusinLipPropertyInLusinHolderProof} and \eqref{eq:ApproxGradientBoundInsideDifferentiabilityProposition}, we get $\metric(X_t(x),X_t(y)) < 1/4$ and $|\apD X_t(x)(y-x)| < 1/4$ for all $t \in [0,T]$.
 Then, the remaining calculations may be performed with continuous lifts to $\R^d$ from which we deduce that, using \eqref{eq:RLF} and \eqref{eq:ODEForApproxGradient}, $\metric (X_t(y) , X_t(x) + \apD X_t (x) (y-x))$ is estimated by
 \begin{align*}
  &\int_0^t |b(s,X_s(y)) - b(s,X_s(x)) - \nabla b(s, X_s(x)) \apD X_s(x) (y-x) | \, ds \\
  &\leq \int_0^t |b(s,X_s(y)) - b(s,X_s(x)) - \nabla b(s, X_s(x)) (X_s(y) - X_s(x)) | \, ds \\
  &\qquad + \int_0^t |\nabla b(s, X_s(x))| \metric ( X_s(y) , X_s(x) + \apD X_s(x) (y-x) ) \, ds. \\
 \end{align*}
 Using \eqref{eq:LusinHolderForSobolevFct} and \eqref{eq:LusinLipPropertyInLusinHolderProof} to estimate the first term on the right-hand side and applying Gr\"onwall's lemma, we find
 \begin{align*}
  &\metric (X_t(y) , X_t(x) + \apD X_t (x) (y-x)) \\
  &\quad \leq \e^{2 g_2(x) + 2 g_2(y)} \left( \int_0^t \Big(g_3(s, X_s(x)) + g_3(s, X_s(y)) \Big) \, ds \right) \exp \left( \int_0^t |\nabla b (s, X_s(x)) | \, ds \right) \metric (x,y)^{1 + \theta^{\prime}}.
 \end{align*}
 If $\metric(x,y) \geq \frac{1}{4} \exp ( -g_2(x) - g_2(y) - \int_0^T |\nabla b(s,X_s(x))| \, ds) $, then 
 \[
   \metric (X_t(y) , X_t(x) + \apD X_t (x) (y-x)) \leq d \leq C(d) \e^{2 g_2(x) + 2 g_2(y)} \exp \left( 2 \int_0^T |\nabla b (s, X_s(x)) | \, ds \right) \metric(x,y)^{1 + \theta^{\prime}}.
 \]
 Thus setting
 \begin{equation}
  g(x) \coloneqq C(d) + C(d) g_2(x) + \int_0^T g_3(s, X_s(x)) \, ds + 2 \int_0^T |\nabla b (s, X_s(x)) | \, ds
 \end{equation}
 gives \eqref{eq:EquationLusinHolderFlowsPropertyTwo}.
 As above, the bounded-compression property of the flow gives
\begin{equation}
    \| g \|_{L^p(\T^d)} \leq C(d,p,\theta',T,L) \left( 1 + \|\nabla b\|_{L^1([0,T];W^{\theta',p}(\T^d;\R^{d\times d}))} \right).
\end{equation}

\subsection{Invariant measures}\label{subsec:InvariantMeasures}

In this section we discuss conditions on the velocity field which ensure the existence of an invariant measure satisfying \eqref{Hp:measure}. Of course, the divergence-free condition implies that the Lebesgue measure is preserved by the flow, and hence \eqref{Hp:measure} is satisfied. However, for many applications the divergence-free framework is too restrictive.

We consider the continuity equation: 

\begin{equation} \tag{CE}\label{eq:ContinuityEquation}
\partial_t \rho + \divergence ( b \rho ) = 0 \text{ in $\R_+ \times \mathbb{T}^d$.}
\end{equation}

\begin{lemma}\label{lemma:EquivMeasureSolution}
 Let $b \in L^1_{\loc}(\R_+; \BV(\T^d; \R^d))$ be $1$-periodic with $\divergence b \in L^1_{\loc}(\R_+; L^{\infty}(\T^d))$ and $X_t$ the RLF associated with $b$. Then the following are equivalent:
 \begin{enumerate}
  \item There exists a measure $\mu$ such that $(X_1)_{\#} \mu = \mu$ with $0 < c \Leb^d \leq \mu \leq C \Leb^d$.\label{item:EquivMeasureSolutionItem1}
  \item There exists a $1$-periodic solution $\rho$ of \eqref{eq:ContinuityEquation} such that $0 < c \leq \rho_t \leq C$ for all $t \in \R_+$. \label{item:EquivMeasureSolutionItem2}
 \end{enumerate}
\end{lemma}

\begin{proof}
To show \ref{item:EquivMeasureSolutionItem1} $\Rightarrow$ \ref{item:EquivMeasureSolutionItem2}, we observe that, since $b$ has bounded divergence, $L^{-1} \Leb^d \leq (X_t)_{\#} \Leb^d \leq L \Leb^d$ for all $t \in [0,1]$. Combining this with \ref{item:EquivMeasureSolutionItem1}, it follows that $c \Leb^d \leq (X_t)_{\#} \mu \leq C \Leb^d$ for all $t \in \R_+$. Hence a $1$-periodic solution is given by $\rho_t$ such that $(X_t)_{\#} \mu = \rho_t \Leb^d$.
 To prove \ref{item:EquivMeasureSolutionItem2} $\Rightarrow$ \ref{item:EquivMeasureSolutionItem1}, we take $\mu = \rho_0 \Leb^d$. Indeed the unique solution of \eqref{eq:ContinuityEquation} with initial datum $\mu$ is given by $t \mapsto (X_t)_{\#} \mu$. Hence $(X_t)_{\#} \mu = \rho_t \Leb^d$, so that $(X_1)_{\#} \mu = \rho_1 \Leb^d = \rho_0 \Leb^d = \mu$.
\end{proof}

\begin{proposition}\label{prop:EquivMeasureDivergence}
  Let $b \in L^1_{\loc}(\R_+; \BV(\T^d; \R^d))$ be $1$-periodic with $\divergence b \in L^1_{\loc}(\R_+; L^{\infty}(\T^d))$ and $X_t$ the RLF associated with $b$. Then the following are equivalent:
 \begin{enumerate}
  \item There exists a measure $\mu$ such that $(X_1)_{\#} \mu = \mu$ with $0 < c \Leb^d \leq \mu \leq C \Leb^d$. \label{item:EquivMeasureDivergenceItem1}
  \item The map $(t,x) \mapsto \int_0^t \divergence b (s, X_s(x)) \, ds$ is uniformly bounded on $\R_+ \times \T^d$, up to null sets. \label{item:EquivMeasureDivergenceItem2}
 \end{enumerate}
\end{proposition}

\begin{proof}
 First, we note that for any $\rho \in L^{\infty}(\R_+ \times \T^d)$ solving \eqref{eq:ContinuityEquation}, for a.e. $(t,x)$, we have
 \begin{equation}\label{eq:EvolutionAlongTrajectories}
  \rho(t, X_t(x)) = \exp \left( - \int_0^t \divergence b (s, X_s(x)) \, ds \right) \rho(0,x).
 \end{equation}
In the smooth setting, this identity is obtained by differentiating the left-hand side in time. It is extended to the non-smooth setting by relying on commutator estimates \cite{DPL89, A04}. For the implication \ref{item:EquivMeasureDivergenceItem1} $\Rightarrow$ \ref{item:EquivMeasureDivergenceItem2}, we note that by Lemma~\ref{lemma:EquivMeasureSolution} there exists a $1$-periodic solution $\rho$ of \eqref{eq:ContinuityEquation} such that 
 \begin{equation}\label{eq:LowerUpperBoundSolution}
  0 < c \leq \rho_t \leq C \quad \forall t \in \R_+.
 \end{equation}
 By \eqref{eq:EvolutionAlongTrajectories},
 \begin{equation}\label{eq:EvolutionAlongTrajectoriesTwo}
  \log \left( \frac{\rho(t, X_t(x))}{\rho(0,x)} \right) = - \int_0^t \divergence b (s, X_s(x)) \, ds
 \end{equation}
 so that \ref{item:EquivMeasureDivergenceItem2} follows from \eqref{eq:LowerUpperBoundSolution}. To prove \ref{item:EquivMeasureDivergenceItem2} $\Rightarrow$ \ref{item:EquivMeasureDivergenceItem1}, 
 we observe that $t \mapsto (X_t)_{\#} \Leb^d$ corresponds to the unique solution of \eqref{eq:ContinuityEquation} with initial datum identically $1$.
 Thus, \eqref{eq:EvolutionAlongTrajectories} implies
 \begin{equation}
  (X_k)_{\#} \Leb^d = \rho_k \Leb^d \quad \text{with} \quad \rho_k(X_k(x)) = \exp \left( - \int_0^k \divergence b (s, X_s(x)) \, ds \right).
  \end{equation}
  By \ref{item:EquivMeasureDivergenceItem2}, $0 < c \leq \rho_k \leq C$ so that $c \Leb^d \leq (X_k)_{\#} \Leb^d \leq C \Leb^d$. 
  Define $\mu_n = \frac{1}{n} \sum_{k = 0}^{n-1} (X_k)_{\#} \Leb^d$ for all integers $n \geq 1$ and note that, up to a subsequence, $\mu_n \stackrel{\star}{\rightharpoonup} \mu$ for some Borel probability measure $\mu$. Since $c \Leb^d \leq \mu_n \leq C \Leb^d$ for all $n \geq 1$, it follows that $c \Leb^d \leq \mu \leq C \Leb^d$. Approximating $X_1$ by a continuous map on a large set and using $\mu_n , \mu \leq C \Leb^d$, we find that $(X_1)_{\#} \mu_n \stackrel{\star}{\rightharpoonup} (X_1)_{\#} \mu$. Combining this with $(X_1)_{\#} \mu_n - \mu_n = \frac{1}{n}((X_n)_{\#} \Leb^d - \Leb^d) \stackrel{\star}{\rightharpoonup} 0$, we deduce that $(X_1)_{\#} \mu = \mu$.
\end{proof}

\section{Preliminaries}
We summarize some preliminary material on ergodic theory (for a more comprehensive treatment of the subject, we refer the reader to~\cite{PW82, AKBH95, MV16}) and properties of maps satisfying Assumption~\ref{assump:LusinLipPlusLusinHolder}. 
\subsection{Ergodic Theory}
Throughout this section, $(M, \mathcal{A}, \mu, T)$ denotes a measure-preserving system, i.e. $(M, \mathcal{A}, \mu)$ is a probability space and $T_{\#} \mu = \mu$.
For every $g\in L^1(M,\mu)$, we define the \emph{maximal function}
\begin{equation}\label{eq:MaximalErgodicFctDef}
     g^{\star}(x) := \sup_{n \geq 1} \dfrac{1}{n} \sum_{i = 0}^{n-1} |g|(T^{i}(x)).
\end{equation}
By a standard interpolation argument (see \cite[Corollary 3.2]{EBMCCJ25}),
\begin{equation}
    \| g^\star\|_{L^p(M,\mu)} \le C(p) \| g\|_{L^p(M,\mu)} \quad \forall p \in (1, \infty), \, \forall g \in L^p(M,\mu).
\end{equation}
Note that $g^{\star}$ is almost invariant under $T$, precisely $g^{\star}(T(x)) \leq 2 g^{\star}(x)$.

\medskip
We recall that a partition  $\xi$ of $(M,\mathcal{A})$ is a countable collection of pairwise disjoint measurable sets whose union is $M$. 
For each $x \in M$, we denote by $\xi(x)$ the unique element of $\xi$ containing $x$.
For any family of partitions $\xi_1, \dots, \xi_\ell$, we define their \emph{join} as
\begin{equation}
    \bigvee_{i=1}^\ell \xi_i = \left\{ \bigcap_{i=1}^\ell A_i : A_i \in \xi_i, \quad i = 1, \dots, \ell \right\}.
\end{equation}

The entropy of a partition is defined as
\begin{equation}
    H_{\mu}(\xi) = - \sum_{A \in \xi} \mu(A) \log(\mu(A)) \qquad \text{with $0 \log 0 \coloneqq 0$}.
\end{equation}

\begin{definition}[Metric Entropy {\cite{ANK59, YS59}}]\label{def:Ent}
 Let $(M, \mathcal{A}, \mu, T)$ be a measure-preserving system and $\xi \subseteq \mathcal{A}$ a partition with finite entropy (i.e., $H_\mu(\xi) < \infty$).
 The \emph{entropy} of $T$ with respect to $\xi$ is
 \begin{equation}\label{eq:entropy1}
  h_\mu(T, \xi) = \lim_{n \to \infty} \dfrac{1}{n} H_{\mu} \left( \xi_n \right) 
  \quad \text{with} \quad \xi_n \coloneqq \bigvee_{i = 0}^{n} T^{- i} \xi
 \end{equation}
 where $T^{-i} \xi = \{ T^{-i}(A) : A \in \xi \}$ denotes the \emph{pull-back partition}. 
 Then, the \emph{entropy} of $T$ is defined as
 \begin{equation}
  h_\mu (T) := \sup_{\xi} h_{\mu}(T, \xi)
 \end{equation}
 where the supremum is taken over all finite partitions.
\end{definition}
Metric entropy behaves well under iterations:
\begin{equation}\label{eq:PropertyUnderIterations}
    h_{\mu}(T^j) = j h_{\mu}(T) \quad \forall j \geq 1.
\end{equation}

Next proposition provides a lower bound on entropy. The proof follows from the Shannon-McMillan-Breiman theorem \cite[Theorem 9.3.1]{MV16} and the Radon-Nikodym theorem as in the proof of \cite[Proposition p.98]{RM81}. 

\begin{proposition}\label{prop:ApplicationOfSMB}
 Let $(M, \mathcal{A}, \mu, T)$ be a measure-preserving system and $\pi$ a probability measure such that $\mu \ll \pi$. Then for any partition $\xi$ with $H_\mu(\xi) < \infty$,
 \begin{equation}
  h_{\mu}(T) \geq \int_M \lim_{n \to \infty} \dfrac{1}{n} \left[ - \log \pi \left( \xi_n(x) \right) \right] \, d \mu(x) \quad \text{with $\xi_n$ as in \eqref{eq:entropy1}} 
 \end{equation}
\end{proposition}

Next lemma provides a partition of finite entropy with a condition on the diameter of each element.

\begin{lemma}\label{lemma:ExistenceOfPartitionOfFiniteEntropy}
 Let $\mu$ be a probability measure, $\rho \colon \T^d \times \T^d \to (0,1)$ and $a \in L^1(\T^d; \mu)$ non-negative with 
 \begin{equation}
     \log \rho(x,y) \geq - (a(x) + a(y)), 
     \quad
     \text{for every $(x,y)$}
 \end{equation}
 Then there exists a partition $\xi \subseteq \Borel$ of finite entropy such that if $y \in \xi(x)$ then $\metric(x,y) < \rho(x,y)$. 
\end{lemma}
\begin{proof}
 Consider level-sets of $a$, $A_n = \{ n \leq a < n+1 \}$.
 Since $a \in L^1(\T^d; \mu)$, $\sum_{n = 0}^{\infty} n \mu(A_n) < \infty$ and hence $\sum_{n = 0}^{\infty} - \log \mu(A_n) \mu (A_n) < \infty$ by \cite[Lemma 1]{RM81}. For each $A_n$, consider its intersection with the grid of cubes with sides of length comparable to $d^{-1} \e^{-(2 n + 2)}$, denoted by $\mathcal{G}_n$, to obtain a new partition $\xi$. We make use of the elementary inequality
\begin{equation}\label{eq:ElementaryPropertyOfEntropyFct}
    \sum_{i = 1}^{n} \phi(x_i) \leq \log(n) \left( \sum_{i = 1}^n x_i \right) + \phi \left( \sum_{i = 1}^n x_i \right),
    \quad x_i\in [0,1], \quad \phi(s) := - s \log s,
\end{equation}
to estimate the following:
 \begin{align*}
     H_{\mu}(\xi) &= \sum_{n = 0}^{\infty} \sum_{D \in \mathcal{G}_n} - \log \mu(D \cap A_n) \mu(D \cap A_n) \stackrel{\eqref{eq:ElementaryPropertyOfEntropyFct}}{\leq} \sum_{n = 0}^{\infty} \left[ \mu(A_n) \log (\# \mathcal{G}_n) - \log \mu(A_n) \mu (A_n)  \right] \\
     &\leq C(d) \sum_{n = 0}^{\infty} (1 + n) \mu (A_n) + \sum_{n = 0}^{\infty} - \log \mu(A_n) \mu (A_n) < \infty.
 \end{align*}
 Finally, for any $x,y \in \T^d$ such that $y \in \xi (x)$, we have $x,y \in D \cap A_n$ for some $n$ and a cube $D$ with sides of length $d^{-1} \e^{-(2 n + 2)}$. 
 Thus
 \begin{equation}
  \metric (x,y) \leq \e^{- (2 n + 2)} < \e^{-(a(x) + a(y))} \leq \rho(x,y).
 \end{equation}
\end{proof}

\subsection{Approximate differentiability and Lyapunov exponents}\label{subsec:ApDiffLyapunovExps}

\begin{definition}
Let $F: \mathbb{T}^d \to \mathbb{T}^d$ be a map and $x_0 \in \mathbb{T}^d$. The map $F$ is approximately differentiable at $x_0$ if there exists a matrix $A \in \mathbb{R}^{d \times d}$ such that (in a local chart)
\begin{equation}
    \ap \lim_{x \to x_0} \frac{|F(x) - F(x_0) - A(x - x_0)|}{|x - x_0|} = 0.
\end{equation}
In this case, we write $\apD F(x_0) = A$ and call $\apD F(x_0)$ the \emph{approximate differential} or \emph{approximate gradient} of $F$ at $x_0$.
\end{definition}

Here $\ap \lim_{x \to x_0}$ denotes the limit restricted to a set with full Lebesgue density in $x_0$, where density is intended in the classical sense with respect to the Lebesgue measure (see for instance \cite{LCERFG15} or \cite[Subsection 4.1]{EBMCCJ25} for precise definitions).

When it exists, the approximate differential is unique. Additionally, any function $F \in C^1(\mathbb{T}^d; \mathbb{T}^d)$ is everywhere approximately differentiable, with its approximate differential coinciding with the classical differential, i.e., $\apD F(x) = \nabla F(x)$ for all $x \in \mathbb{T}^d$.

The chain rule can be extended to approximately differentiable mappings as follows: let $(\T^d, \Borel, \mu, T)$ and $(\T^d, \Borel, \mu, S)$ be two measure-preserving systems satisfying Assumption~\ref{assump:LusinLipPlusLusinHolder} with $\mu \ll \Leb^d$, then $T \circ S$ is $\mu$-a.e. approximately differentiable and 
  \begin{equation}\label{eq:ChainRuleForMPS}
  \apD(T \circ S)(x) = (\apD T \circ S)(x) \apD S(x) \quad \text{for $\mu$-a.e. $x \in \T^d$.}
 \end{equation}
 As a consequence, $\apD(T^n)$ forms a cocycle over $T$, which due to the multiplicative ergodic theorem \cite{VIO68, DR79, LA02, MV14, LBYP23}, leads to the existence of Lyapunov exponents (from Lemma~\ref{lemma:ApproxPartitionAndBound}, we will deduce that $\apD T \in \GL_d(\R)$ $\mu$-a.e. and $(\apD T)^{-1}$ is $\log$-integrable if $T$ satisfies Assumption~\ref{assump:LusinLipPlusLusinHolder}).

\begin{theorem}[{\cite[Theorem 4.6 \& Remark 3.11]{EBMCCJ25}}]\label{thm:LyapunovFirst}
    Let $(\T^d, \Borel, \mu, T)$ be a measure-preserving system with $\mu \ll \Leb^d$ and satisfying \ref{item:AssumpLusinLipPlusLusinHoldeItemTwo}.
    Assume $T$ is $\mu$-a.e. invertible and $\apD T (x) \in \GL_d(\R)$ for $\mu$-a.e. $x \in \T^d$ with
    \begin{equation}
     \int_{\T^d} \log^+ |(\apD T)^{-1}| \, d \mu < \infty.
    \end{equation}
    Then there exists a set $\Gamma \in \Borel$ of full $\mu$-measure and a function $k \colon \Gamma \to \N_{\geq 1}$ such that for all $x \in \Gamma$ there exists:
    \begin{itemize}
  \item numbers $\lambda_1(x) > \ldots > \lambda_{k(x)}(x)$ taking values in $\R \cup \{ - \infty \}$ and
  \item a direct sum decomposition $\R^d = E^1_x \oplus \ldots \oplus E^{k(x)}_x$
 \end{itemize}
 for which the following holds:
 \begin{enumerate}
  \item the maps $x \mapsto k(x)$, $x \mapsto \lambda_i(x)$ and $x \mapsto E_x^{i}$ are defined on $\Gamma$ and are measurable; \label{item:METMeasurableMaps}
  \item $k \circ T = k$, $\lambda_i \circ T = \lambda_i$ and $\apD T(x) E_x^{i} = E_{T(x)}^{i}$; \label{item:Invariance}
  \item for all $v \in E^{i}_x \setminus \{ 0 \}$, it holds that \label{item:METLyapunovExps}
  \begin{equation}
   \lim_{n \to \infty} \frac{1}{n} \log |\apD (T^n)(x) v| = \lambda_i(x).
   \end{equation} 
 \end{enumerate}
\end{theorem}

We call $m_i(x) \coloneqq \dim E_x^{i}$ the multiplicity of $\lambda_i(x)$.
For all $x \in \Gamma$, we define $E^{u}(x) = \oplus_{\lambda_i(x) > 0} E_x^{i}$ the \emph{unstable} directions and $E^0(x) = \oplus_{\lambda_i(x) \leq 0} E_x^{i}$ the \emph{stable-central} directions. Note that $\R^d = E^{u}(x) \oplus E^{0}(x)$ and by \ref{item:Invariance},
\begin{equation}\label{eq:Covariance}
    \apD T(x) E^{u}(x) = E^{u}(T(x)), \quad \apD T(x) E^{0}(x) = E^{0}(T(x)) \quad \forall x \in \Gamma.
\end{equation}
This will be used in the proof of Theorem~\ref{thm:PesinGeneral}.

Next lemma is a refined version of \cite[Proposition 4.3]{EBMCCJ25} needed for the proof of Theorem~\ref{thm:PesinRLF}.

\begin{lemma}\label{lemma:ApproxPartitionAndBound}
 Let $(\T^d, \Borel, \mu, T)$ be a measure-preserving system satisfying Assumption~\ref{assump:LusinLipPlusLusinHolder} with $C(\mu)^{-1} \Leb^d \leq \mu \leq C(\mu) \Leb^d$. 
 Then, $T$ is $\mu$-a.e. approximately differentiable with $|\apD T(x)| \leq \e^{3 g(x)}$. Additionally,  there exists a countable partition (up to a null set) $\xi$ of finite entropy, i.e. $H_{\mu}(\xi) < \infty$, such that for all $A \in \xi$ there exists an injective $\Phi_A \in C^{1, \theta}(\overline{B}; \T^d)$ with $B$ an open ball such that $\overline{A} \subseteq B$, $\Phi_A = T$ on $A$ and $|\det (\nabla \Phi_A)| \geq c(\mu)$ on $B$.
\end{lemma}

\begin{proof}
 Consider the level sets
\begin{equation}
    A_n := \{x\in \T^d : n \leq g(x) < n+1\},
    \qquad n\geq 0.
\end{equation}
Since $g\in L^1(\T^d;\mu)$, the partition $\{A_n\}_{n\geq 0}$ has finite entropy. 
Clearly, $T|_{A_n}$ is $e^{2n +2}$-Lipschitz and $\apD T|_{A_n}$ is $\theta$-H\"older continuous.
For each $n$ denote by $\mathcal{G}_n$ the grid of cubes with sides of length $\ell(d,\theta,\mu) \e^{-\frac{5 d (n+1)}{\theta}}$ with $\ell(d,\theta,\mu) > 0$ to be selected small enough. 
Then, as in the proof of Lemma~\ref{lemma:ExistenceOfPartitionOfFiniteEntropy}, the partition $\{ A_n \cap D : n \geq 0 , D \in \mathcal{G}_n \}$ has finite entropy and both $A_n \cap D$ and $T(A_n \cap D)$ are contained in balls isometric to balls in $\R^d$. Hence, the problem reduces to studying a Lipschitz map on a closed subset $K$ of $\R^d$ whose approximate gradient is $\theta$-H\"older continuous:
 \begin{align}
 |\apD T (x) - \apD T (y)| &\leq \e^{2n + 2} |x-y|^{\theta}, \label{eq:HolderContinuityOneGradientInCoveringLemma}
 \\
 |T(y) - T(x) - \apD T (x) (y - x) | &\leq \e^{2 n + 2} |x-y|^{1 + \theta} \quad \forall x,y \in K. \label{eq:HolderContinuityTwoGradientInCoveringLemma}
 \end{align}
 Then, $T$ and $\apD T$ can be extended uniquely by continuity to $\overline{K}$, so that \eqref{eq:HolderContinuityOneGradientInCoveringLemma} and \eqref{eq:HolderContinuityTwoGradientInCoveringLemma} hold for all $x,y \in \overline{K}$.
 Thus, $T$ agrees with a $C^{1, \theta}$ map $\Phi$ with $\| \Phi \|_{C^{1,\theta}} \leq C(d,\theta) \e^{2 n + 2}$ by Whitney extensions \cite[Chapter VI, Theorem 4]{EMS71}.
 This yields a partition $\xi$ with finite entropy.
 For all $A \in \xi$, we let $B$ be an open ball containing $A$ and note that $\| \Phi_A \|_{C^{1,\theta}} \leq C(d,\theta) \e^{2 n + 2}$ for all $A \subseteq A_n$.

 \medskip
 
 Finally, we assume $A \subseteq A_n$ and show that $\Phi_A$ is injective. First, there exists $c(\mu) > 0$ such that $|\det(\nabla \Phi_A)| \geq c(\mu)$ on $B$. If not, then since $\diam(B) \leq d \cdot\ell(d,\theta,\mu) \e^{-\frac{5 d (n+1)}{\theta}}$ and $\| \Phi_A \|_{C^{1, \theta}} \leq C(d,\theta) \e^{2n + 2}$, we get that $\| \det(\nabla \Phi_A) \|_{L^{\infty}(B)} \leq 2 c(\mu)$.
 But since $\Phi_A = T$ on $A$ and $T_{\#} \mu = \mu$ with $C(\mu)^{-1} \Leb^d \leq \mu \leq C(\mu) \Leb^d$, we derive a contradiction provided $c(\mu)$ is sufficiently small.
 As a consequence, $|(\nabla \Phi_A)^{-1}| \leq C(d, \mu) \e^{2d(n + 1)}$ on $B$.
 Finally, to prove that $\Phi_A$ is globally invertible on $B$, let $x_0$ be the center of $B$ and note that it can be written as
 \begin{equation}
  \Phi_A(x) = \Phi_A(x_0) + \nabla \Phi_A(x_0) (x- x_0) + G_{x_0}(x)    
 \end{equation}
 where 
 \begin{equation}
     \| \nabla G_{x_0} \|_{L^{\infty}} \leq \| \nabla \Phi_A \|_{C^{\theta}} \diam(B)^{\theta} \leq C(d, \theta) \ell(d,\theta,\mu)^\theta \e^{-3d(n+1)}.
 \end{equation}
 Thus, by selecting $\ell(d,\theta,\mu)$ sufficiently small $\Phi_A$ is globally invertible since $\| \nabla G_{x_0} \|_{L^{\infty}} \leq \frac{1}{2} | (\nabla \Phi_A(x_0))^{-1} |^{-1}$.
\end{proof}

Note that since $\Phi_A = T$ on $A$, we get $\nabla \Phi_A = \apD T$ $\mu$-a.e. on $A$. It follows from this lemma that $\apD T(x) \in \GL_d (\R)$ for $\mu$-a.e. $x \in \T^d$ and 
\begin{equation}\label{eq:LowerBoundOnSingularValues}
    |\det (\apD T(x))| \geq c(\mu) \ \text{$\mu$-a.e.} \quad \Rightarrow \Big| (\apD T(x))^{-1} \Big|^{-1} \geq c(\mu) \e^{- C(d) g(x)} \ \text{$\mu$-a.e.}
\end{equation}
Hence, $\log^+|(\apD T)^{-1}|$ is integrable.

\subsection{Iteration estimates} We iterate the regularity estimates from Assumption~\ref{assump:LusinLipPlusLusinHolder}. 
\begin{lemma}\label{lemma:EstimatesAlongIterations}
 Let $(\T^d, \Borel, \mu, T)$ be a measure-preserving system with $\mu \ll \Leb^d$ satisfying Assumption~\ref{assump:LusinLipPlusLusinHolder} with $p \in (1, \infty]$, $\theta \in (0,1)$ and $g \in L^p(\T^d; \mu)$. Then with $g^{\star} \in L^p(\T^d; \mu)$ given by Equation~\eqref{eq:MaximalErgodicFctDef}, it holds that for all $n \geq 1$ and 
 $x,y \in \T^d$, up to a null set:
 \begin{align}
  \metric (T^n(x) , T^n(y)) &\leq \e^{n(g^{\star}(x) + g^{\star}(y))} \metric (x,y); \label{eq:EstimatesAlongIterationsOne} \\
  |\apD (T^n)(x)| &\leq \e^{3 n g^{\star}(x)}; \label{eq:EstimatesAlongIterationsTwo} \\
  |\apD (T^n)(x) - \apD (T^n)(y)| &\leq \e^{4n(1 + g^{\star}(x) + g^{\star}(y))} \metric (x,y)^{\theta}; \label{eq:EstimatesAlongIterationsThree} \\
  \metric ( T^n(y) , T^n(x) + \apD (T^n)(x) (y-x) ) &\leq \e^{6n( d + g^{\star}(x) + g^{\star}(y))} \metric(x,y)^{1 + \theta} \quad \text{if $\metric(x,y) < 1/2$.} \label{eq:EstimatesAlongIterationsFour}
 \end{align}
\end{lemma}
  
 \begin{proof}
  Let $g \in L^p(\T^d ; \mu)$ be the function coming from Assumption~\ref{assump:LusinLipPlusLusinHolder}.
  It follows from \cite[Proposition 4.3]{EBMCCJ25} that
  \begin{equation}\label{eq:BoundOnApproxDerivativeBasedOnPreviousResult}
      | \apD T (x) | \leq \e^{3g(x)}.
  \end{equation}
  We define 
  \begin{equation}
     g_n^{\star}(x) = \sum_{k = 0}^{n-1} g(T^k(x)), \quad x\in \mathbb{T}^d 
  \end{equation}
  and note that
  \[
   g_n^{\star} + g\circ T^n = g_{n+1}^{\star} \quad \text{and} \quad g^{\star} = \sup_{n \geq 1} \dfrac{1}{n} g_n^{\star}.
  \]
  By Assumption~\ref{assump:LusinLipPlusLusinHolder}, \eqref{eq:EstimatesAlongIterationsOne} holds for $n = 1$. 
  Then we observe that for any $n \geq 1$, 
  \[
   \metric (T^{n+1}(x) , T^{n+1}(y)) \leq \e^{g(T^n (x)) + g(T^n (y))} \metric (T^n (x) , T^n (y))
  \]
  and by iterating we find \eqref{eq:EstimatesAlongIterationsOne} with $g_n^{\star}$ in place of $n g^{\star}$. Then, Equation \eqref{eq:EstimatesAlongIterationsOne} follows since $g_n^{\star} \leq n g^{\star}$.
  \\
  By \eqref{eq:BoundOnApproxDerivativeBasedOnPreviousResult}, it is clear that \eqref{eq:EstimatesAlongIterationsTwo} holds for $n = 1$.
  Thanks to \eqref{eq:ChainRuleForMPS}, we find \eqref{eq:EstimatesAlongIterationsTwo}:
  \begin{equation}\label{eq:IteratedGradientBound}
   |\apD (T^{n+1})(x)| \leq \prod_{j = 0}^{n} |\apD T (T^j (x))| \leq \prod_{j = 0}^{n} \e^{3 g (T^j (x))} = \e^{3 g_{n+1}^{\star}(x)}.
  \end{equation}
  \\
  Finally, by induction, we will prove that \begin{equation}\label{eq:WhatWeProveEstimatesAlongIterationsThree}
      |\apD (T^n)(x) - \apD (T^n)(y)| \leq n \e^{4 (g_n^{\star}(x) + g_n^{\star}(y))} \metric (x,y)^{\theta} \quad \forall n \geq 1
  \end{equation}
  which implies \eqref{eq:EstimatesAlongIterationsThree}. Clearly \eqref{eq:WhatWeProveEstimatesAlongIterationsThree} holds for $n = 1$. By induction, assume \eqref{eq:WhatWeProveEstimatesAlongIterationsThree} holds for some $n$ and prove it for $n + 1$: by \eqref{eq:ChainRuleForMPS} we have
  \begin{align}
  \begin{split}\label{eq:FirstStepOnModulusOfContOfGradient}
   |\apD (T^{n+1})(x) - \apD (T^{n+1})(y)| &= |\apD T (T^n (x)) \apD (T^n)(x) - \apD T(T^n (y)) \apD (T^n)(y)| \\
   &\leq |\apD T (T^n (x)) - \apD T(T^n (y))| |\apD (T^n)(x)| \\
   &\qquad + |\apD T(T^n (y))| |\apD (T^n)(x) - \apD (T^n)(y)|.
  \end{split}
  \end{align}
  Using Assumption~\ref{assump:LusinLipPlusLusinHolder} and \eqref{eq:IteratedGradientBound}, the first addend on the right-hand side can be estimated by 
  \begin{align*}
      \e^{3 g_n^{\star}(x)} \e^{g(T^n(x)) + g(T^n(y))} \metric (T^n(x), T^n(y))^{\theta} &\stackrel{}{\leq} \e^{3 (g_{n+1}^{\star}(x) + g_{n+1}^{\star}(y))} \e^{\theta(g_n^{\star}(x) + g_n^{\star}(y))} \metric (x,y)^{\theta} \\
      &\leq \e^{4 (g_{n+1}^{\star}(x) + g_{n+1}^{\star}(y))} \metric (x,y)^{\theta}
  \end{align*}
  where we used \eqref{eq:EstimatesAlongIterationsOne} with $g_n^{\star}$ in place of $n g^{\star}$, that we proved above.
  By \eqref{eq:BoundOnApproxDerivativeBasedOnPreviousResult} and the inductive assumption, the last addend in Equation~\eqref{eq:FirstStepOnModulusOfContOfGradient} can be estimated by 
  \[
   \e^{3 g (T^n(y))} \cdot n \e^{4 (g_n^{\star}(x) + g_n^{\star}(y))} \metric (x,y)^{\theta} \leq n \e^{4 (g_{n+1}^{\star}(x) + g_{n+1}^{\star}(y))} \metric (x,y)^{\theta}.
  \]
  Plugging the last two estimates into \eqref{eq:FirstStepOnModulusOfContOfGradient} gives \eqref{eq:WhatWeProveEstimatesAlongIterationsThree} for $n+1$.
  Finally, we assume $\metric(x,y) < 1/2$ and by induction, we prove that
  \begin{equation}\label{eq:EstimatesAlongIterationsFourWhatIsProved}
   \metric ( T^n(y) , T^n(x) + \apD (T^n)(x) (y-x) ) \leq (6d)^n \e^{6(g_n^{\star}(x) + g_n^{\star}(y))} \metric(x,y)^{1 + \theta} \quad \forall n \geq 1
  \end{equation}
  which implies \eqref{eq:EstimatesAlongIterationsFour}. Equation~\eqref{eq:EstimatesAlongIterationsFourWhatIsProved} holds for $n = 1$. By induction, assume it holds for some $n$ and prove it for $n+1$. Observe that if $(6d)^{n+1} \e^{6(g_{n+1}^{\star}(x) + g_{n+1}^{\star}(y))} \metric(x,y)^{1 + \theta} \geq d$ then it immediately holds for $n+1$.
  Therefore, we assume $(6d)^{n+1} \e^{6(g_{n+1}^{\star}(x) + g_{n+1}^{\star}(y))} \metric(x,y)^{1 + \theta} < d$.
  Using \eqref{eq:EstimatesAlongIterationsOne} with $g_n^{\star}$ in place of $n g^{\star}$, \eqref{eq:IteratedGradientBound} and the inductive assumption we find that 
  \begin{equation*}
      \metric(T^n(x), T^n(y)) < 1 / 6, \ |\apD (T^n)(x)(y-x)| \leq 1/6 \text{ and } \metric ( T^n(y) , T^n(x) + \apD (T^n)(x) (y-x) ) \leq 1/6.
  \end{equation*}
   Then, by \eqref{eq:ChainRuleForMPS}, we have
  \begin{equation}
  \begin{split}
   \apD (T^{n+1})(x) (y-x) &= \apD T (T^n(x)) (T^n(y) - T^n(x)) \\
   &\quad + \apD T (T^n(x)) \Big( T^n(x) + \apD (T^n)(x)(y-x) - T^n(y) \Big).
  \end{split}
  \end{equation}
  Therefore,
  \begin{equation}\label{eq:InductionFourthAssumptionInProof}
   \begin{split}
    &\metric \Big( T^{n+1}(y), T^{n+1}(x) + \apD (T^{n+1})(x) (y-x) \Big) \\
    &\quad \leq \metric \Big( T(T^n(y)) , T(T^n(x)) + \apD T (T^n(x)) (T^n(y) - T^n(x)) \Big) \\
    &\qquad + |\apD T (T^n(x))| \metric \Big( T^n(y), T^n(x) + \apD (T^n)(x) (y-x) \Big).
   \end{split}
  \end{equation}
  Using Assumption~\ref{assump:LusinLipPlusLusinHolder} and \eqref{eq:EstimatesAlongIterationsOne} with $g_n^{\star}$ in place of $n g^{\star}$, the first addend on the right-hand side of \eqref{eq:InductionFourthAssumptionInProof} is estimated by
  \begin{equation}
  \begin{split}
   \e^{g(T^n(x)) + g(T^n(y))} \metric ( T^n(x) , T^n(y) )^{1 + \theta} &\leq \e^{g(T^n(x)) + g(T^n(y))} \e^{2 ( g_n^{\star}(x) + g_n^{\star}(y) )} \metric (x,y)^{1 + \theta} \\
   &\leq \e^{2 ( g_{n+1}^{\star}(x) + g_{n+1}^{\star}(y) )} \metric (x,y)^{1 + \theta}.
   \end{split}
  \end{equation}
  Using the inductive assumption and \eqref{eq:BoundOnApproxDerivativeBasedOnPreviousResult}, the last addend of \eqref{eq:InductionFourthAssumptionInProof} is estimated by
  \begin{equation}
   \e^{3 g (T^n(x))} \cdot (6d)^n \e^{6 (g_n^{\star}(x) + g_n^{\star}(y))} \metric(x,y)^{1 + \theta} \leq (6d)^n \e^{6(g_{n+1}^{\star}(x) + g_{n+1}^{\star}(y))} \metric(x,y)^{1 + \theta}.
  \end{equation}
  Plugging the two last estimates into \eqref{eq:InductionFourthAssumptionInProof} gives \eqref{eq:EstimatesAlongIterationsFourWhatIsProved} for $n+1$.
 \end{proof}

\section{Proof of Theorem~\ref{thm:PesinRLF} and Theorem~\ref{thm:PesinGeneral}}

We show that Theorem~\ref{thm:PesinGeneral} implies Theorem~\ref{thm:PesinRLF}. The remainder of the section is devoted to the proof of Theorem~\ref{thm:PesinGeneral}.

\begin{proof}[Proof of Theorem~\ref{thm:PesinRLF}]
 By Theorem \ref{thm:flow_est}, $X_1$ satisfies Assumption~\ref{assump:LusinLipPlusLusinHolder}. We conclude using Theorem~\ref{thm:PesinGeneral}.
\end{proof}

\subsection{Overview of the ideas of the proof}\label{subsec:Overview} We outline the ideas of the proof and the main challenges related to the irregularity of $T$. Recall that, by Theorem~\ref{thm:LyapunovFirst}, we have the decomposition
\[
\mathbb{R}^d = E^{u}(x) \oplus E^{0}(x), \quad 
\text{for $\mu$-almost every $x\in \mathbb{T}^d$.}
\]
Here $E^{u}(x)$ denotes the unstable subspace corresponding to the positive Lyapunov exponents, while $E^{0}(x)$ denotes the stable-central subspace corresponding to the non-positive Lyapunov exponents. We will use $E^{u}_r(x) = E^{u}(x) \cap B_r$ and $E^{0}_r(x) = E^{0}(x) \cap B_r$ with $r \ll 1$.

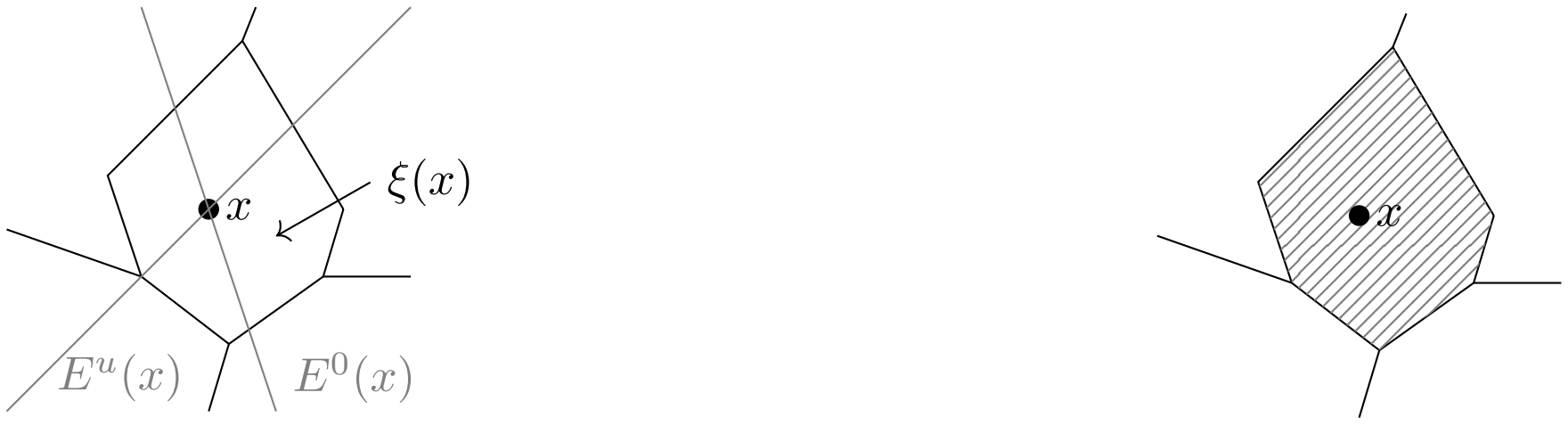
\begin{figure}
    \centering
    \begin{subfigure}[t]{0.5\textwidth}
        \centering
        \begin{tikzpicture}
        \draw[black] (1,0) -- (0.25,1.25) -- (-0.75, 0.25) -- (-0.5, -0.5) -- (0.15, -1) -- (0.85, -0.5) -- (1,0);
        \draw[black] (0.25,1.25) -- (0.35, 1.5);
        \draw[black] (-0.5, -0.5) -- (-1.5, -0.15);
        \draw[black] (0.15, -1.0) -- (0.0, -1.5);
        \draw[black] (0.85, -0.5) -- (1.5, -0.5);
        \filldraw[black] (0,0) circle (2pt) node[anchor=west]{$x$};
        \draw[gray] (-1.5, -1.5) -- (1.5, 1.5);
        \draw[gray] (0.5, -1.5) -- (-0.5, 1.5);
        \draw[gray] (0.5,-1.25) node[anchor=west]{$E^0(x)$};
        \draw[gray] (-1.25,-1.25) node[anchor=west]{$E^{u}(x)$};
        \draw[black, ->] (1.2, 0.2) -- (0.5,-0.2);
        \draw[black] (1.2, 0.2) node[anchor=west]{$\xi(x)$};
        \end{tikzpicture}
        \caption{Stable and unstable directions at a point $x$.}
    \end{subfigure}%
    ~ 
    \begin{subfigure}[t]{0.5\textwidth}
        \centering
        \begin{tikzpicture}
        \draw[black] (1,0) -- (0.25,1.25) -- (-0.75, 0.25) -- (-0.5, -0.5) -- (0.15, -1) -- (0.85, -0.5) -- (1,0);
        \fill[pattern color=gray, pattern=north east lines] (1,0) -- (0.25,1.25) -- (-0.75, 0.25) -- (-0.5, -0.5) -- (0.15, -1) -- (0.85, -0.5) -- (1,0);
        \draw[black] (0.25,1.25) -- (0.35, 1.5);
        \draw[black] (-0.5, -0.5) -- (-1.5, -0.15);
        \draw[black] (0.15, -1.0) -- (0.0, -1.5);
        \draw[black] (0.85, -0.5) -- (1.5, -0.5);
        \filldraw[black] (0,0) circle (2pt) node[anchor=west]{$x$};
        \end{tikzpicture}
        \caption{Foliation of $\xi(x)$ by unstable leaves.}
    \end{subfigure}
    \caption{Partitions, stable and unstable directions.}
    \label{fig:PartitionsAndDirections}
\end{figure}

For the sake of simplicity, assume that the measure-preserving system $(\T^d, \Borel, \mu, T)$ is ergodic. This implies that there exists an integer $j$ such that $\dim(E^{u}(x)) = j$ $\mu$-a.e.
The proof of Theorem~\ref{thm:PesinGeneral} is based on Proposition~\ref{prop:ApplicationOfSMB} which requires building a partition $\xi$ (with $\diam(\xi(x)) \ll r$ for all $x$) for which we estimate the exponential decay of $\Leb^d(\xi_{n}(x))$ as $n \to \infty$, where $\xi_n(x)$ is the element of the partition $\xi_n = \bigvee_{i = 0}^{n} T^{- i} \xi$ containing $x$.
 To do so, we decompose $\xi_{n}(x)$ into unstable leaves (see Figure~\ref{fig:PartitionsAndDirections})
\[
 \xi_{n}(x) \cap (x + y + E^{u}_{r}(x)) \quad \text{where $y \in E^0(x)$}
\]
and prove
\begin{equation}\label{eq:UnifBoundOnHausdorffMeasure}
 \Haus^j(T^n(\xi_{n}(x) \cap (x + y + E^{u}_{r}(x)))) \leq D < \infty
\end{equation}
for some $D$ independent of $n$. This is expected for two reasons:
\begin{enumerate}
    \item $T^n(\xi_{n}(x) \cap (x + y + E^{u}_{r}(x)))$ is contained in $\xi(T^n(x))$ by definition of $\xi$; \label{item:ImageContainedInOriginalPartition}
    \item $T^n$ is expanding in the direction $E^{u}(x)$ meaning $T^n(\xi_{n}(x) \cap (x + y + E^{u}_{r}(x)))$ will be a \newline $(E^{0}(T^n(x)), E^{u}(T^n(x)))$-graph with small dispersion (see Subsection~\ref{subsec:ManeProofGraphs} for a definition), see Figure~\ref{fig:SmallDispersionStreching}. \label{item:ExpandingInUnstableDirections}
\end{enumerate}
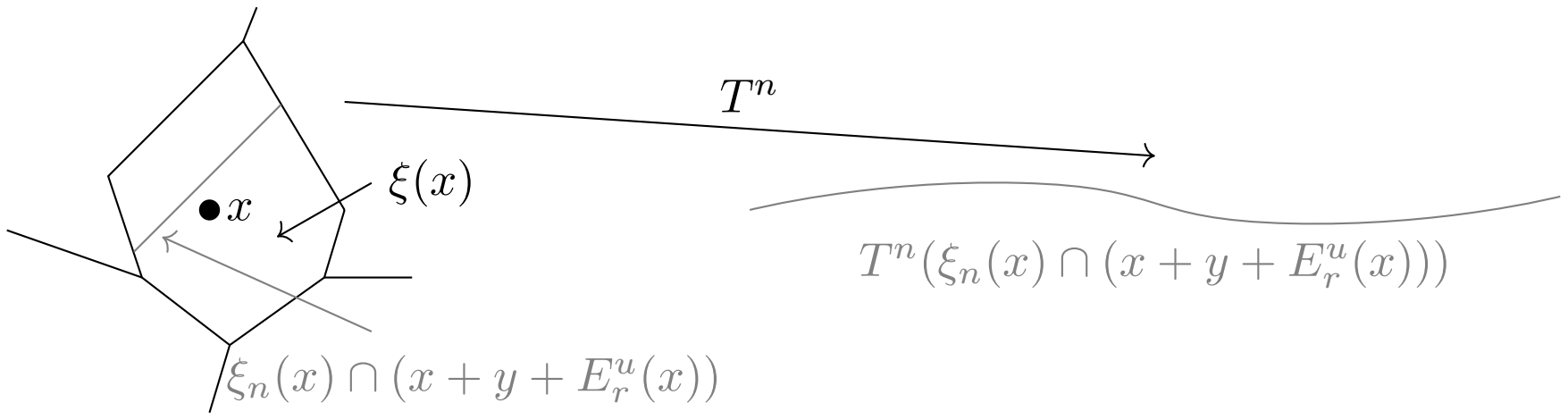
\begin{figure}
    \centering
\begin{tikzpicture}
\draw[black] (1,0) -- (0.25,1.25) -- (-0.75, 0.25) -- (-0.5, -0.5) -- (0.15, -1) -- (0.85, -0.5) -- (1,0);
\draw[black] (0.25,1.25) -- (0.35, 1.5);
\draw[black] (-0.5, -0.5) -- (-1.5, -0.15);
\draw[black] (0.15, -1.0) -- (0.0, -1.5);
\draw[black] (0.85, -0.5) -- (1.5, -0.5);
\filldraw[black] (0,0) circle (2pt) node[anchor=west]{$x$};
\draw[gray] (-0.56, -0.31) -- (0.53, 0.78);
\draw[gray, ->] (1.2,-0.9) -- (-0.35, -0.2);
\draw[gray] (0,-1.25) node[anchor=west]{$\xi_{n}(x) \cap (x + y + E^{u}_{r}(x))$};
 \draw[->]  (1,0.8) -- (7,0.4);
 \draw[black] (4,0.6) node[anchor=south]{$T^n$};
\draw [gray, xshift=4cm] plot [smooth, tension=1] coordinates { (0,0) (2,0.2) (4,-0.1) (6,0.1)};
\draw[gray] (7,-0.1) node[anchor=north]{$T^n(\xi_{n}(x) \cap (x + y + E^{u}_{r}(x)))$};
\draw[black, ->] (1.2, 0.2) -- (0.5,-0.2);
\draw[black] (1.2, 0.2) node[anchor=west]{$\xi(x)$};
\end{tikzpicture}
\caption{Small dispersion preserved in expanding directions.}
\label{fig:SmallDispersionStreching}
\end{figure}
By designing $\xi$ to be a sufficiently fine partition, any set satisfying these two conditions needs to have bounded $j$-dimensional Hausdorff measure.
To conclude the proof based on \eqref{eq:UnifBoundOnHausdorffMeasure}, we rely on
\begin{equation}\label{eq:ChangeOfVariableFormula}
 \int_{\xi_n(x) \cap ( x + y + E^{u}_{r}(x))} |\det(\apD (T^n)(z) |_{E^{u}(x)} )| \, d \Haus^j(z) = \Haus^j \Bigg(T^n\Big(\xi_{n}(x) \cap (x + y + E^{u}_{r}(x))\Big) \Bigg).
\end{equation}
With $n$ large, we expect
\begin{equation}\label{eq:EstimateWithLyapunov}
 \fint_{\xi_n(x) \cap ( x + y + E^{u}_{r}(x))} |\det(\apD (T^n)(z) |_{E^{u}(x)} )| \, d \Haus^j(z) \gtrsim \exp\left\{ n \left( \sum_{i = 1}^{k(x)} \lambda_i^+(x) m_i(x) \right) \right\}
\end{equation}
and therefore $\Leb^d(\xi_n(x))$ decays exponentially in $n$ with the rate given by the sum of positive Lyapunov exponents. Proposition~\ref{prop:ApplicationOfSMB} then gives Equation~\eqref{eq:RuelleGeneralFormulaInTheorem}.

\subsection{Challenges and solutions}
We list the main challenges and how these are addressed.
\begin{enumerate}
 \item In \ref{item:ExpandingInUnstableDirections}, $T^n$ was said to be expanding in the direction $E^{u}(x)$. 
 However, a priori, this is only true for a large number of iterations of $T$. Hence, we replace $T$ by $T^N$ with $N \gg 1$. This trick was already present in the original Ma{\~n}{\'e} approach \cite{RM81}, see also (iv) below.
 
 Moreover, $T^n$ is only expanding in $x$. Since $T^n$ has so little regularity, ensuring that this remains true on the full set $\xi_n(x) \cap (x + y + E^{u}(x))$ requires building a sufficiently fine partition of finite entropy. 
 To build such a partition, we rely on
 \[
  |\apD T(x) - \apD T(y)| \leq \e^{g(x) + g(y)} \metric(x,y)^{\theta}
 \]
 from Assumption~\ref{assump:LusinLipPlusLusinHolder} and Lemma~\ref{lemma:ExistenceOfPartitionOfFiniteEntropy}. This constitutes one of the key challenges in our low-regularity framework.
 
 \item To prove \ref{item:ExpandingInUnstableDirections}, we proceed by induction using Lemma~\ref{lemma:AboutImagesOfGraphsWithDispersion}. This lemma essentially states that if $E^{u}(x)$ and $E^{0}(x)$ are uniformly non-aligned and the gradient of $T$ has quantitatively small oscillation on a graph $G \ni x$ with small dispersion, then $T(G)$ also has small dispersion. We select $K$ a large compact set where $E^{u}(x)$ and $E^{0}(x)$ are uniformly non-aligned. To close an inductive argument, we require $T(x) \in K$ which may be false. To remedy this, we let $\tau$ be the return time of $K$ and ensure that the partition is finer whenever $\tau$ is large. 
 This is sufficient to close an inductive argument passing from $x$ to $T^{\tau(x)}(x)$. 
 This challenge was also present in Ma\~{n}\'{e}'s work \cite{RM81} and addressed similarly.
 \item We claimed \eqref{eq:ChangeOfVariableFormula} which a priori requires $T \in C^1$. To address this issue, we approximate $T$ with more regular mappings, see Lemma~\ref{lemma:ApproxPartitionAndBound}.
 \item To make \eqref{eq:EstimateWithLyapunov} rigorous, we replace $T$ by $T^N$ with $N \gg 1$ so that
 \begin{equation}
     \log |\det(\apD T (x)|_{E^{u}(x)})| \geq \sum_{i = 1}^{k(x)} \lambda_i^{+}(x) m_i(x) - \eps \quad \forall x \in K
 \end{equation}
 where $K$ is a large compact set with $\Leb^d(K^c) < \eps$.
 Using Lemma~\ref{lemma:ExistenceOfPartitionOfFiniteEntropy}, we build a sufficiently fine partition such that
\begin{equation}\label{eq:HeuristicsOne}
     \log |\det(\apD T (z)|_{\mathrm{Tan}_z G})| \geq \sum_{i = 1}^{k(x)} \lambda_i^{+}(x) m_i(x) - 2 \eps \quad \text{if $z \in \xi(x) \cap K \cap G$}
 \end{equation}
 and if $G$ is a $(E^{0}(x),E^{u}(x))$-graph of small dispersion (see Subsection~\ref{subsec:ManeProofGraphs}). Then, we write
 \begin{equation}\label{eq:HeuristicsTwo}
     \log |\det(\apD (T^n) (z)|_{\mathrm{Tan}_z G})| = \sum_{i = 0}^{n-1} \log |\det(\apD T (T^{i}(z))|_{\mathrm{Tan}_{T^{i}(z)}T^{i}(G)})|
 \end{equation}
 where $\mathrm{Tan}_{T^{i}(z)}T^{i}(G)$ denotes the tangent space of $T^{i}(G)$ at $T^{i}(z)$.

 Note that we cheated since $T^{i}(G)$ may not have well-defined tangent spaces. This is overcome by approximating by more regular mappings, using Lemma~\ref{lemma:ApproxPartitionAndBound}.
 If $T^{i}(z) \in K$, then we use \eqref{eq:HeuristicsOne}; but if $T^{i}(z) \not\in K$, then we rely on the estimate \eqref{eq:LowerBoundOnSingularValues}. 
 Using the smallness of $K^c$ combined with the $L^p$-integrability of $g$ with $p > 1$, the contribution of the terms from $T^{i}(z) \not\in K$ can be shown to be negligible, leading to \eqref{eq:EstimateWithLyapunov}.
\end{enumerate}

\subsection{A concrete example: Arnold's Cat map}\label{subsec:CatMap}
\begin{figure}
    \centering
    \begin{subfigure}[t]{0.3\textwidth}
        \centering
        \begin{tikzpicture}[scale=0.4]
                \draw[black]  (0,0) -- (10,0);
                \draw[black]  (0,0) -- (0,10);
                \draw[black, dotted] (5, 0) -- (5, 10);
                \draw[black] (10, 0) -- (10, 10);
                \draw[black, dotted] (0, 5) -- (10, 5);
                \draw[black] (0, 10) -- (10, 10);
                \draw[black, ->] (5, 5) -- (9.255, 7.630);
                \draw[black, ->] (5, 5) -- (7.630, 0.745);
                \draw[black] (9.255, 7.630) node[anchor=south]{$v_1$};
                \draw[black] (7.630, 0.745) node[anchor=west]{$v_2$};
                \filldraw[color=darkgray!60, fill=darkgray!50, thick] (0,0) -- (0,5) -- (5,5) -- (5,0) -- (0,0);
        \end{tikzpicture}
        \caption{We investigate the evolution of the colored square.}
    \end{subfigure}%
    ~
    \begin{subfigure}[t]{0.3\textwidth}
        \centering
        \begin{tikzpicture}[scale=0.4]
            \draw[black]  (0,0) -- (10,0);
            \draw[black]  (0,0) -- (0,10);
            \draw[black, dotted] (5, 0) -- (5, 10);
            \draw[black] (10, 0) -- (10, 10);
            \draw[black, dotted] (0, 5) -- (10, 5);
            \draw[black] (0, 10) -- (10, 10);
            \filldraw[color=darkgray!60, fill=darkgray!50, thick] (0,0) -- (0,5) -- (2.5,0) -- (0,0);
            \filldraw[color=darkgray!60, fill=darkgray!50, thick] (0,10) -- (5,5) -- (2.5,10) -- (0,10);
            \filldraw[color=darkgray!60, fill=darkgray!50, thick] (10,0) -- (5,10) -- (10,5) -- (10,0);
        \end{tikzpicture}
        \caption{Figure of the colored square through $A_{\operatorname{Cat}}^{-1}$.}
    \end{subfigure}%
    ~
    \begin{subfigure}[t]{0.3\textwidth}
        \centering
        \begin{tikzpicture}[scale=0.4]
            \draw[black]  (0,0) -- (10,0);
            \draw[black]  (0,0) -- (0,10);
            \draw[black, dotted] (5, 0) -- (5, 10);
            \draw[black] (10, 0) -- (10, 10);
            \draw[black, dotted] (0, 5) -- (10, 5);
            \draw[black] (0, 10) -- (10, 10);
            \filldraw[color=darkgray!60, fill=darkgray!50, thick] (0,0) -- (0,1.66) -- (1,0) -- (0,0);
            \filldraw[color=darkgray!60, fill=darkgray!50, thick] (0,10) -- (6.66,0) -- (7,0) -- (1,10) -- (0,10);
            \filldraw[color=darkgray!60, fill=darkgray!50, thick] (6.66,10) -- (7,10) -- (10,5) -- (6.66,10);
            \filldraw[color=darkgray!60, fill=darkgray!50, thick] (10,0) -- (10,1.66) -- (5,10) -- (4,10) -- (10,0);
            \filldraw[color=darkgray!60, fill=darkgray!50, thick] (4,0) -- (5,0) -- (0,7.5) -- (0,6.66) -- (4,0);
            \filldraw[color=darkgray!60, fill=darkgray!50, thick] (10,6.66) -- (10,7.5) -- (8.33,10) -- (8,10) -- (10,6.66);
            \filldraw[color=darkgray!60, fill=darkgray!50, thick] (8.33,0) -- (8,0) -- (5,5) -- (8.33,0);
        \end{tikzpicture}
        \caption{Figure of the colored square through $A_{\operatorname{Cat}}^{-2}$.}
    \end{subfigure}
    \caption{Evolution of the colored square through $A_{\operatorname{Cat}}^{-1}$.
   }
   \label{fig:BackwardEvolutionOfSquares}
\end{figure}
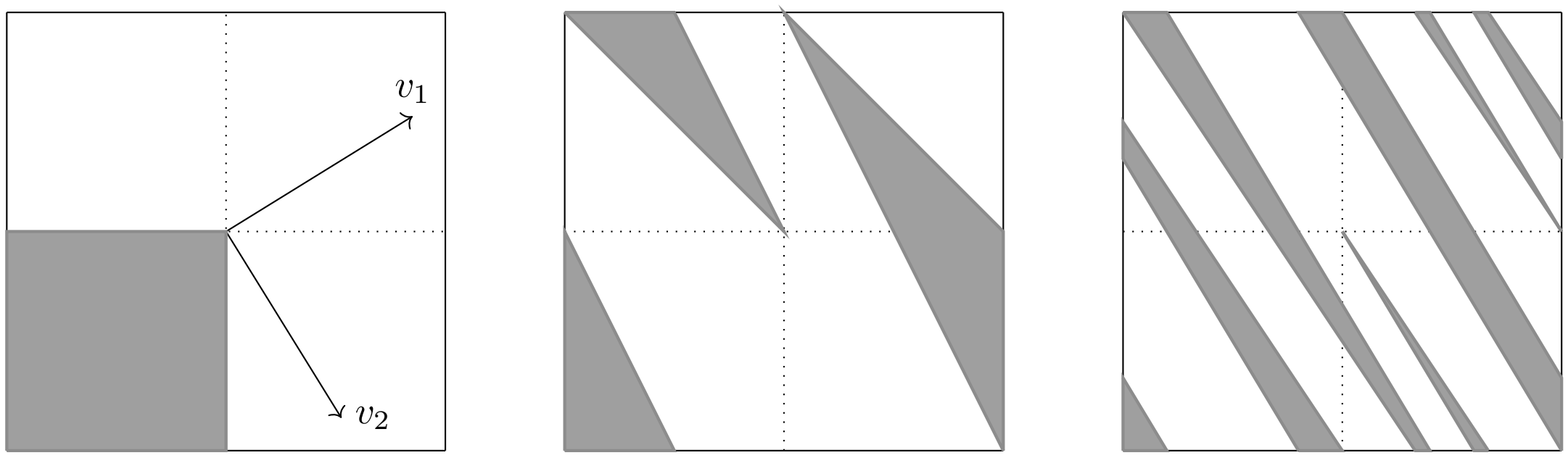

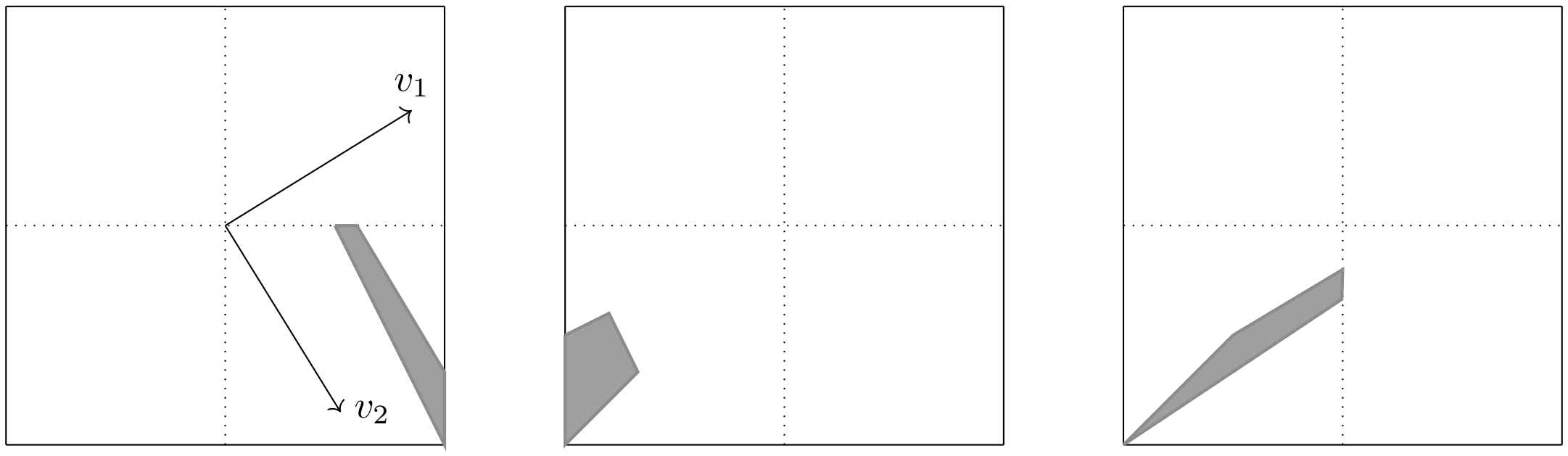
\begin{figure}
    \centering
    \begin{subfigure}[t]{0.3\textwidth}
        \centering
        \begin{tikzpicture}[scale=0.4]
            \draw[black]  (0,0) -- (10,0);
            \draw[black]  (0,0) -- (0,10);
            \draw[black, dotted] (5, 0) -- (5, 10);
            \draw[black] (10, 0) -- (10, 10);
            \draw[black, dotted] (0, 5) -- (10, 5);
            \draw[black] (0, 10) -- (10, 10);
            \filldraw[color=darkgray!60, fill=darkgray!50, thick] (7.5,5) -- (8,5) -- (10,1.66) -- (10,0) -- (7.5,5);
            \draw[black, ->] (5, 5) -- (9.255, 7.630);
            \draw[black, ->] (5, 5) -- (7.630, 0.745);
            \draw[black] (9.255, 7.630) node[anchor=south]{$v_1$};
            \draw[black] (7.630, 0.745) node[anchor=west]{$v_2$};
        \end{tikzpicture}
        \caption{We follow the evolution of the colored element.}
    \end{subfigure}%
    ~
    \begin{subfigure}[t]{0.3\textwidth}
        \centering
        \begin{tikzpicture}[scale=0.4]
            \draw[black]  (0,0) -- (10,0);
            \draw[black]  (0,0) -- (0,10);
            \draw[black, dotted] (5, 0) -- (5, 10);
            \draw[black] (10, 0) -- (10, 10);
            \draw[black, dotted] (0, 5) -- (10, 5);
            \draw[black] (0, 10) -- (10, 10);
            \filldraw[color=darkgray!60, fill=darkgray!50, thick] (0,2.5) -- (1,3) -- (1.66,1.66) -- (0,0) -- (0,2.5);
        \end{tikzpicture}
        \caption{Image of the colored element through $A_{\operatorname{Cat}}$.}
    \end{subfigure}%
    ~
    \begin{subfigure}[t]{0.3\textwidth}
        \centering
        \begin{tikzpicture}[scale=0.4]
            \draw[black]  (0,0) -- (10,0);
            \draw[black]  (0,0) -- (0,10);
            \draw[black, dotted] (5, 0) -- (5, 10);
            \draw[black] (10, 0) -- (10, 10);
            \draw[black, dotted] (0, 5) -- (10, 5);
            \draw[black] (0, 10) -- (10, 10);
            \filldraw[color=darkgray!60, fill=darkgray!50, thick] (2.5,2.5) -- (5,4) -- (4.98,3.32) -- (0,0) -- (2.5,2.5);
        \end{tikzpicture}
        \caption{Image of the colored element through $A_{\operatorname{Cat}}^2$.}
    \end{subfigure}
    \caption{Evolution of an element of $\xi_2$ under the action of $A_{\operatorname{Cat}}$.}
    \label{fig:EvolutionForwardOfOneElement}
\end{figure}

The aim of this subsection is to give an overview of  Ma{\~n}{\'e}'s proof  \cite{RM81} for Arnold's Cat map with invariant measure equal to the Lebesgue measure and we 
show how Proposition~\ref{prop:ApplicationOfSMB} can be used to obtain lower bounds on entropy.
{Readers familiar with \cite{RM81} should skip this subsection.}
For a related discussion on entropy of linear endomorphisms based on the Brin-Katok theorem, we refer to \cite[Section 9.4.3]{MV16}. The Cat map is the linear endomorphism $T \colon \T^2 \to \T^2$ defined by
\begin{equation}
    T(x,y) = 
    A_{\operatorname{Cat}}
    \begin{pmatrix}
        x \\
        y 
    \end{pmatrix}
    =
    \begin{pmatrix}
        2 & 1 \\
        1 & 1
    \end{pmatrix}
    \begin{pmatrix}
        x \\
        y 
    \end{pmatrix},
    \quad (x,y)\in \mathbb{R}^2 \ \operatorname{mod} \ \Z^2.
\end{equation}
The eigenvalues $\theta_i$ and associated eigenvectors of the matrix $A_{\operatorname{Cat}}$ are given by: 
\begin{equation}
    \theta_1 = \frac{3 + \sqrt{5}}{2} > 1, \quad v_1 = \sqrt{\frac{2}{5 - \sqrt{5}}} \begin{pmatrix}
        1 \\
        \frac{- 1 + \sqrt{5}}{2}
    \end{pmatrix}, \quad
    \theta_2 = \frac{3 - \sqrt{5}}{2} < 1,
    \quad v_2 = \sqrt{\frac{2}{5 + \sqrt{5}}}\begin{pmatrix}
        1 \\
        \frac{- 1 - \sqrt{5}}{2}
    \end{pmatrix}.
\end{equation}
Since $v_1$ and $v_2$ are orthonormal, any point $x \in \R^2$ rewrites as $x = \langle x, v_1 \rangle v_1 + \langle x, v_2 \rangle v_2$ and for any $m \in \Z$, $T^m x = \langle x, v_1 \rangle \theta_1^m v_1 + \langle x, v_2 \rangle \theta_2^m v_2$.
As a partition $\xi$, we take the grid of 4 identical squares. For each square $C \in \xi$, $T^{-m}(C)$ shrinks by a factor $\theta_1^{-m}$ in the direction $v_1$ and expands by a factor $\theta_2^{-m}$ in the direction $v_2$, see Figure~\ref{fig:BackwardEvolutionOfSquares}.
Any element of $\xi_n$ (as defined in \eqref{eq:entropy1}) is obtained by intersecting such shapes and therefore we expect
\begin{equation}\label{eq:BoundOnDecayOfElementsInPartitionAsNDecreases}
    \Leb^2 ( \xi_n(x) ) \leq \theta_1^{-n}.
\end{equation}
Thus,
\begin{equation}
    \Leb^2 ( \xi_n(x)) \leq \theta_1^{-n} \quad \text{i.e.} \quad - \log \Leb^2 ( \xi_n(x)) \geq n \log \theta_1.
\end{equation}
Proposition~\ref{prop:ApplicationOfSMB} then gives $h_{\Leb^2}(T) \geq \log \theta_1$.
To prove \eqref{eq:BoundOnDecayOfElementsInPartitionAsNDecreases}, we exploit \ref{item:ImageContainedInOriginalPartition} and \ref{item:ExpandingInUnstableDirections} from Subsection~\ref{subsec:Overview}. 
Any element of $\xi_n$ is rewritten as 
\[
 \xi_n(x) = \bigcup_{y \in E^{0}} \xi_n(x) \cap (x + y + E^{u})
\]
where $E^{u} = \spn(v_1)$ and $E^{0} = \spn(v_2)$.
By definition of $\xi_n$, $T^n(\xi_n(x)) \subseteq \xi(T^n(x))$ and $T^n$ applied to $\xi_n(x) \cap (x + y + E^{u})$ expands the segment in the direction $v_1$ by a factor $\theta_1^n$, see Figure~\ref{fig:EvolutionForwardOfOneElement}.
However, since $T^n(\xi_n(x) \cap (x + y + E^{u}))$ is a segment contained in an element of $\xi$, we deduce
\begin{equation}
    \Haus^1(\xi_n(x) \cap (x + y + E^{u})) \leq \theta_1^{-n} \Haus^1(T^n(\xi_n(x) \cap (x + y + E^{u}))) \leq \theta_1^{-n}
\end{equation}
and thus since $E^{u}$ and $E^0$ are orthogonal,
\[
 \Leb^2 ( \xi_n(x) ) = \int_{E^0} \Haus^1(\xi_n(x) \cap (x + y + E^{u})) \, d \Haus^1(y) \leq \theta_1^{-n}
\]
as desired.

\subsection{Ma{\~n}{\'e}'s proof of Pesin's formula and graphs}\label{subsec:ManeProofGraphs}
\begin{figure}
\begin{tikzpicture}
\draw[black, thick] (-2,1) -- (3,-1);
\draw[black, thick] (-1.5,-1) -- (2,1);
\draw [gray, thick] plot [smooth, tension=1] coordinates { (-1.3,-0.3) (0,0) (1,0.6) (1.5,0.8)};
\filldraw[black] (1.9,0.8) node[anchor=west]{$W$};
\filldraw[black] (2.5,-0.6) node[anchor=west]{$U$};
\filldraw[gray] (-1.5,-0) node[anchor=west]{$G$};
\end{tikzpicture}
\caption{Sketch of a $(U,W)$-graph with small dispersion.}\label{fig:SketchGraphWithSmallDispersion}
\end{figure}
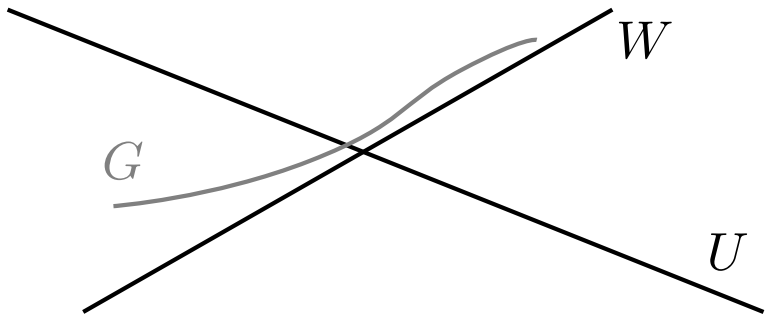

The first proof of Pesin's formula \cite{YBP77} relies on Pesin theory, i.e. the existence of stable and unstable manifolds. In \cite{RM81}, Ma{\~n}{\'e} realized that the formula can be proved using a simplified argument which avoids the use of Pesin theory. His proof relies on the construction of a good partition together with the analysis of the behavior of graphs under expanding maps, also required for our proof. 
Consider two linear subspaces $U, W \subseteq \R^d$. We write $\R^d = U \oplus W$ if every element $v \in \R^d$ has a unique expression $v = u + w$ with $u \in U$ and $w \in W$. We call $\pi_U, \pi_W \colon \R^d \to \R^d$ the unique maps such that
\[
 v = \pi_U(v) + \pi_W(v), \quad \pi_U(v) \in U, \quad \pi_W(v) \in W, \quad \forall v \in \R^d.
\]
In other words, $\pi_U$, $\pi_W$ are projection maps.
We write $| \cdot |$ for the operator norm i.e. $| \pi | = \sup_{v \in \R^d \setminus \{ 0 \} } \frac{|\pi v |}{|v|}$.
For any $U, W \subseteq \R^d$ linear subspaces such that $\R^d = U \oplus W$ we define
\[
 \gamma(U, W) = \max \left( |\pi_U|, |\pi_W| \right).
\]
This quantity measures how close $U$ and $W$ are to being orthogonal. 
The closer $\gamma(U, W)$ is to $1$, the closer $U$ and $W$ are to being orthogonal.
Similarly, the closer $\gamma(U, W)$ is to $+ \infty$ , the more $U$ and $W$ are aligned.
Still, in the setting $\R^d = U \oplus W$, 
a subset $G \subseteq \R^d$ is a $(U, W)$-graph if there exists an open subset $O \subseteq W$ and a differentiable map $\Psi \colon O \to U$ such that
\[
 G = \{ w + \Psi(w) : w \in O \}.
\]
The quantity
\[
 \sup \left\{ \dfrac{|\Psi(w) - \Psi(w^{\prime})|}{|w - w^{\prime}|} : w, w^{\prime} \in O, w \neq w^\prime \right\}
\]
is called the \emph{dispersion} of the $(U, W)$-graph $G$. The dispersion measures how flat $G$ is along translations of $W$, see Figure~\ref{fig:SketchGraphWithSmallDispersion} for a sketch. 
Indeed, if $G = c + W$, then its dispersion is $0$.

Consider $A \in \mathbb{R}^{d \times d}$ and let $A|_W \colon W \to \mathbb{R}^d$ be the restriction of $A$ to $W$. 
We denote by $|\det(A|_W)|$ the modulus of the determinant of the matrix representing the linear map $A|_W \colon W \to A W$ with respect to any pair of orthonormal bases 
(with the understanding that it is zero when $A|_W$ is not injective).

The content of the next lemma is essentially part of the argument of Ma{\~n}{\'e} when proving \eqref{eq:AboutDeterminantsSmallPerturbations} for $C^{1,\theta}$ diffeomorphisms. Due to this lemma, up to removing a small set where $\apD T$ is large, $|\det(\apD T(x) |_E)|$ remains close to $|\det(\apD T(x) |_W)|$ provided $E$ is a $(U,W)$-graph with sufficiently small dispersion.

\begin{lemma}\label{lemma:SmallDispersionSmallJacobian}
 Let $\R^d = U \oplus W$, $R \geq 1$ and $\eps > 0$. 
 There exists a constant $c = c(d,\eps, R) \in (0,\frac{1}{2})$ such that the following holds:
 For every linear subspace $E \subseteq \R^d$ which is a $(U, W)$-graph of dispersion less than $c$ we have
 \begin{equation}\label{eq:EqInSmallDispersionSmallJacobian}
  \big| |\det(A|_W)| - |\det(A|_E)| \big| < \eps \quad \forall A \in \R^{d \times d} \text{ with $|A| \leq R$.}
 \end{equation}
\end{lemma}

\begin{proof}
 Let $\Psi \colon W \to U$ be the mapping such that $E = \{ w + \Psi(w) \}$.
 Notice that $\Psi$ is linear and $\sup_{w \in W \setminus \{ 0 \}} \frac{|\Psi(w)|}{|w|} \leq c$. 
 Since $\R^d = U \oplus W$ and $\Psi$ is linear, $w \mapsto w + \Psi(w)$ is injective and $\dim (E) = \dim(W) =: m$.
 Let $\{ e_1, \ldots, e_m \}$ be an orthonormal basis of $W$.
 Using Gram-Schmidt orthonormalization to the vectors $e_i + \Psi(e_i)$, we get an orthonormal basis $\{ f_1, \ldots, f_m \}$ of $E$ such that
 \begin{equation}\label{eq:DifferenceOfBases}
  \sup_{i = 1, \ldots, m} |e_i - f_i| \leq \delta(c)
 \end{equation}
 where $\delta(c) \to 0$ as $c \to 0$.
 Define $G_W, G_E \colon \R^{d \times d} \to \R^{m \times m}_{\sym}$ by
 \begin{equation}
  G_W(A) = \left( \langle A e_i , A e_j \rangle \right)_{i,j = 1}^m, \quad G_E(A) = \left( \langle A f_i , A f_j \rangle \right)_{i,j = 1}^m
 \end{equation}
 and observe that $|\det(A|_F)| = \sqrt{\det(G_F(A))}$ for $F = W,E$. 
 For all $i,j$, we have
 \begin{equation}
  \begin{split}
   \left| \langle A e_i , A e_j \rangle - \langle A f_i , A f_j \rangle \right| &\leq \left| \langle A (e_i - f_i) , A e_j \rangle \right| + \left| \langle A f_i , A (e_j - f_j) \rangle \right| \\
   &\leq |A|^2 |e_i - f_i| + |A|^2 |e_j - f_j| \leq 2 |A|^2 \delta(c)
  \end{split}
 \end{equation}
where we used \eqref{eq:DifferenceOfBases} in the last inequality.
As a consequence,
\begin{equation}\label{eq:DifferenceGramMatrices}
 |G_W(A) - G_E(A)| \leq C(d) |A|^2 \delta(c) \leq C(d) R^2 \delta(c).
\end{equation}
Moreover, $|G_E(A)|, |G_W(A)| \leq C(d) R^2$.
Since the map $M \mapsto \sqrt{\det(M)}$ is uniformly continuous on compact subsets of positive semidefinite matrices, there exists $\eta > 0$ such that for all $G_1, G_2 \geq 0$ with $|G_1|, |G_2| \leq C(d) R^2$ and $|G_1 - G_2| < \eta$, we have $|\sqrt{\det(G_1)} - \sqrt{\det(G_2)}| < \eps$.
Thus by choosing $c > 0$ sufficiently small (using \eqref{eq:DifferenceGramMatrices}) so that $|G_E(A) - G_W(A)| < \eta$, we get \eqref{eq:EqInSmallDispersionSmallJacobian}.
\end{proof}

\subsection{Proof of Theorem~\ref{thm:PesinGeneral}}\label{subsec:ReductionToKeyClaim} Set $\SumLya(x) \coloneqq \sum_{i=1}^{k(x)} \lambda_i^+(x)\, m_i(x)$. 
It suffices to prove
\begin{equation}\label{eq:LowerBoundOnEntropyToProve}
 h_{\mu}(T) \geq \int_{\T^d}
 \SumLya(x) \, d \mu(x),
\end{equation}
since the other inequality follows by the Ruelle inequality, proved in this context in \cite[Theorem 5.2]{EBMCCJ25}.
\bigskip
\\
\textit{Step 1: First reduction.}
By Lemma~\ref{lemma:EstimatesAlongIterations}, there exists $g \in L^p(\T^d; \mu)$ such that for all $x,y \in \T^d$
 \begin{align}
  \metric (T^n(x) , T^n(y)) &\leq \e^{n(g^{\star}(x) + g^{\star}(y))} \metric(x,y); \label{eq:EstimatesAlongIterationsOneInProof} \\
  |\apD (T^n)(x)| &\leq \e^{3 n g^{\star}(x)}; \label{eq:EstimatesAlongIterationsTwoInProof} \\
  |\apD (T^n)(x) - \apD (T^n)(y)| &\leq \e^{4n(1 + g^{\star}(x) + g^{\star}(y))} \metric (x,y)^{\theta}; \label{eq:EstimatesAlongIterationsThreeInProof} \\
  \metric ( T^n(y) , T^n(x) + \apD (T^n)(x) (y-x) ) &\leq \e^{6n( d + g^{\star}(x) + g^{\star}(y))} \metric(x,y)^{1 + \theta} \quad \text{if $\metric(x,y) < 1/2$.}\label{eq:EstimatesAlongIterationsFourInProof}
 \end{align}
 For any $j = 0, \ldots, d$, we define 
 \begin{equation}
     \Sigma_j := \{ x \in \T^d : \dim E^{u}(x) = j \}.
 \end{equation}
 It follows from Theorem~\ref{thm:LyapunovFirst} that $T^{-1}(\Sigma_j) = \Sigma_j$.
 Consider the set of indices $J = \{ j = 0, \ldots, d : \mu(\Sigma_j) > 0 \}$. For every $j\in J$, we define the conditional probability measure 
 \[
  \mu_j(A) := \dfrac{\mu(A \cap \Sigma_j)}{\mu(\Sigma_j)} \quad \forall A \in \Borel,
 \]
 which is clearly invariant, i.e. $T_{\#} \mu_j = \mu_j$.
 From the measure decomposition
 $\mu = \sum_{j \in J} \mu(\Sigma_j) \mu_j$ we obtain the entropy decomposition
  \[
 h_{\mu}(T) = \sum_{j \in J} \mu(\Sigma_j) h_{\mu_j} (T).
\]
Hence, it suffices to prove the inequality
\begin{equation}\label{eq:PesinForPartsOfTheMeasure}
 h_{\mu_j}(T) \geq \int_{\T^d} \SumLya(x) \, d \mu_j(x) \quad \forall j \in J.
\end{equation}
For $j = 0$, this inequality is clearly true since $\lambda^+ = 0$ on $\Sigma_0$.
We fix some non-zero $j \in J$ and prove \eqref{eq:PesinForPartsOfTheMeasure} for $\nu: = \mu_j$.  Note that $\nu \leq C(T, \mu) \mu$ and $\nu \leq C(T, \mu) \Leb^d$.
\bigskip
\\
\textit{Step 2: Construction of a good compact subset.}
Fix $\eps>0$.
By Theorem~\ref{thm:LyapunovFirst}, the maps $x \mapsto E^{u}(x)$ and $x \mapsto E^{0}(x)$ are measurable. 
Hence there exists a compact set $K_1 \subseteq \T^d$ with $\nu(\T^d \setminus K_1) < \frac{\eps}{3}$ such that the maps $x \mapsto E^{u}(x), E^{0}(x)$ are continuous on $K_1$ and 
\begin{equation}\label{eq:NeverTooAligned}
  \alpha \coloneqq \sup_{x \in K_1} \gamma(E^{u}(x), E^{0}(x)) < \infty.
\end{equation}
By Theorem~\ref{thm:LyapunovFirst}, there exists an integer $N \geq 1$, a compact set $K_2 \subseteq \Sigma_j$ and constants $\lambda > \beta > 1$ so that $\nu(\T^d \setminus K_2) < \frac{\eps}{3}$ and
\begin{align}
 \log \left| \det \Big( \apD(T^{nN})(x) |_{E^{u}(x)} \Big) \right| \geq n N \left( \SumLya(x) - \eps \right) \quad \forall x \in K_2, \, \forall n \geq 1; \label{eq:BoundFromBelowOnDeterminant} \\
 |\apD (T^{n N})(x) v | \geq \lambda^n |v| \quad \forall x \in K_2, \, \forall v \in E^{u}(x), \, \forall n \geq 1; \label{eq:DefOfLambda} \\
  |\apD (T^{n N})(x) v | \leq \beta^n |v| \quad \forall x \in K_2, \, \forall v \in E^{0}(x), \, \forall n \geq 1. \label{eq:DefOfBeta}
\end{align}
Equation~\eqref{eq:BoundFromBelowOnDeterminant} is a consequence of Theorem~\ref{thm:LyapunovFirst} combined with standard linear algebra facts (see \cite[Eq. (3.17) \& (3,18)]{EBMCCJ25} for a more detailed justification).
Finally, there exists a constant $L \geq d$ such that $\nu( \{ g^{\star} > L \} ) < \frac{\eps}{4}$.
Call $K_3 \subseteq \{ g^{\star} \leq L \}$ a compact set such that $\nu(\T^d \setminus K_3) < \frac{\eps}{3}$ and note that
\begin{equation}\label{eq:GlobalyHolderOnLevelSet}
 | \apD (T^n)(x) - \apD (T^n)(y) | \leq \e^{C L n} \metric (x,y)^{\theta} \quad \forall x,y \in K_3.
\end{equation}
\begin{equation}\label{eq:GlobalyHolderTwoOnLevelSet}
 \metric ( T^n(y), T^n(x) + \apD (T^n)(x) (y-x) ) \leq \e^{C L n} \metric (x,y)^{1 + \theta} \quad \forall x,y \in K_3, \text{ with $\metric(x,y) < 1/2$}.
\end{equation}
The desired good large compact set is $K = K_1 \cap K_2 \cap K_3$ which satisfies $\nu(\T^d \setminus K) < \eps$.

We define $S = T^N$ and note that $(\T^d, \Borel, \mu, S)$ is a measure-preserving system satisfying 
Assumption~\ref{assump:LusinLipPlusLusinHolder} with $p$, $\theta$ and a function $\overline{g} = \overline{g}_N \in L^p(\T^d ; \mu)$ with 
\begin{equation}
    \| \overline{g} \|_{L^p(\T^d ; \mu)} \leq C N \left( 1 + \| g \|_{L^p(\T^d; \mu)} \right).
\end{equation}
\medskip
\\
\textit{Step 3: Construction of a partition.}
Call $\eta$ the partition obtained from Lemma~\ref{lemma:ApproxPartitionAndBound} applied to the measure-preserving system $(\T^d, \Borel, \mu, S)$. We will join $\eta$ with $\{ K , \T^d \setminus K \}$ and another partition $\zeta$ which we build now. 
By Lemma~\ref{lemma:SmallDispersionSmallJacobian}, there exists $c = c(d,\eps, L,N)$ such that for every $x \in K$ and every linear subspace $E \subseteq \R^d$ which is a $(E^0(x), E^{u}(x))$-graph with dispersion bounded by $c$, we have
 \begin{equation}\label{eq:ApplicationOfLemmaAboutGraphs}
  \big| |\det(\apD S(x)|_E)| - |\det(\apD S(x)|_{E^{u}(x)})| \big| < \eps/2.
 \end{equation}
 Using the elementary inequality
 \begin{equation}\label{eq:el_det}
     | |\det(A)| - |\det(B)| | \leq C(d) ( |A|^{j-1} + |B|^{j-1} ) |A-B|, \quad A,B\in {\rm GL}_j(\mathbb{R}),
 \end{equation}
 and the fact that $(\T^d, \Borel, \mu, S)$ satisfies Assumption~\ref{assump:LusinLipPlusLusinHolder} with $\overline{g}$, we find that
 \begin{align*}
  \big| |\det(\apD S(y)|_E)| - |\det(\apD S(x)|_{E^{u}(x)})| \big| < \eps/2 + C(d) \e^{3 d (\overline{g} (x) + \overline{g} (y))} \metric (x,y)^{\theta}, \quad \forall x \in K, \, y \in \T^d.
 \end{align*}
 Hence, if 
 \begin{equation}
    \metric(x,y)^{\theta} \leq \frac{\eps}{2 C(d)} \e^{-3d (\overline{g}(x) + \overline{g}(y))} 
 \end{equation}
 then
 \begin{equation}\label{eq:AboutDeterminantsSmallPerturbations}
  \big| |\det(\apD S(y)|_E)| - |\det(\apD S(x)|_{E^{u}(x)})| \big| < \eps, \quad \forall x \in K, \, y \in \T^d.
 \end{equation}
 Firstly, we want our partition $\zeta$ to be such that \eqref{eq:AboutDeterminantsSmallPerturbations} is satisfied if $x$ and $y$ are in the same element of $\zeta$. Therefore, we define 
 \begin{equation}
     \rho_1(x,y) = \left( \frac{\eps}{2 C(d)} \right)^{1 / \theta} \e^{-3d \theta^{-1} (\overline{g}(x) + \overline{g}(y))}.
 \end{equation}
 Call $\tau = \tau_K \colon \T^d \to \N_{\geq 1} \cup \{ + \infty \}$ the return time of $K$ with respect to the map $S$, given by $\tau_K (x) = \min \{ j \geq 1 : S^j(x) \in K \}$ with $\min \emptyset \coloneqq + \infty$.
 Then $\tau_K \mathbbm{1}_K \in L^1(\T^d, \mu)$ by Kac's lemma \cite[Theorem 2.44]{METW10}, applied on an ergodic decomposition of the space (see \cite[Theorem 5.1.3]{MV16}).

 Secondly, let $\delta = \delta(N, L, \beta, \lambda,c,\alpha)> 0$ to be chosen later (in particular, it will need to satisfy Equations~\eqref{eq:FirstAssumtionOnDeltaInDispersionLemma} and \eqref{eq:SecondAssumtionOnDeltaInDispersionLemma}). 
 Then, since 
 \begin{equation}
     |\apD (S^{\tau(x)})(x) - \apD(S^{\tau(x)})(y)| < \e^{C L N \tau(x)} \metric(x,y)^\theta,
 \end{equation}
 we would like (with $C_0(d,\theta,\mu)$ sufficiently large)
 \begin{equation}
  \e^{C_0(d,\theta,\mu) L N \tau(x)} \metric(x,y)^\theta \leq \delta   
 \end{equation}
 whenever $x,y \in K$ are in the same element of the partition.
 Thus, due to Equation~\eqref{eq:GlobalyHolderOnLevelSet}, we set 
 \begin{equation}\label{eq:DefinitionOfRhoTwo}
     \rho_2(x) = \delta^{1 / \theta} \e^{ - C_0 (d,\theta,\mu) L N \theta^{-1} \tau(x) \mathbbm{1}_K(x)}
 \end{equation}
Thirdly, we want that for all $x \in K$
 \begin{equation}\label{eq:InclusionInDecomposition}
     \zeta(x) \subseteq \left\{ x + y_1 + y_2 : y_1 \in E^{0}(x), y_2 \in E^{u}(x), |y_1|, |y_2| \leq 10^{-2} \right\}
 \end{equation}
 so that the diameter of $\zeta(x)$ is less than one tenth of the injectivity radius of $\T^d$.
 By \eqref{eq:NeverTooAligned}, there exists $\rho_3 \in (0,10^{-2})$ such that for all $x \in K$, $B_{\rho_3}(x)$ is contained in the right-hand side of \eqref{eq:InclusionInDecomposition}.
 
 To satisfy the three desired properties, we set $\rho \colon \T^d \times \T^d \to (0,1)$ to be $\rho(x,y) = \min \{ \rho_1(x,y), \rho_2(x), \rho_3 \}$.
 Since both $\tau \mathbbm{1}_K$ and $\overline{g}$ are integrable, Lemma~\ref{lemma:ExistenceOfPartitionOfFiniteEntropy} with $\rho$ gives a partition $\zeta$ such that if $y \in \zeta(x)$ then $\metric(x,y) < \rho(x,y)$.
 In the remainder of the proof, we will consider the partition $\xi = \eta \vee \zeta \vee \{ K, \T^d \setminus K\}$.
 Since $H_{\mu}(\xi) < \infty$ and $\nu \leq C(T, \mu) \mu$, we get $H_{\nu}(\xi) < \infty$.
\bigskip
\\
\textit{Step 4: Reduction to  Key Claim.}
By \eqref{eq:PropertyUnderIterations} and Proposition~\ref{prop:ApplicationOfSMB} applied with $\mu = \nu$ and $\pi = \Leb^d$,
\begin{equation}\label{eq:ApplicationOfSMB}
\begin{split}
   N h_{\nu}(T) &= h_{\nu}(S)  
   \geq \int_{\T^d} \lim_{n \to \infty} \frac{1}{n} [- \log \Leb^d(\xi_n(x))] \, d \nu(x).  
\end{split}
\end{equation}
By Birkhoff's ergodic theorem \cite[Theorem 2.30]{METW10}
\[
 \int_{\T^d} \lim_{n \to \infty} \frac{1}{n} \# \{ 0 \leq j \leq n-1 : S^j(x) \not\in K \} \, d \nu(x) = \nu(\T^d \setminus K) < \eps.
\]
Therefore, by Chebyshev's inequality, we find
\[
 \nu \left( \left\{ x \in \T^d : \lim_{n \to \infty} \frac{1}{n} \# \{ 0 \leq \ell \leq n-1 : S^\ell(x) \not\in K \} > \sqrt{\eps} \right\} \right) < \sqrt{\eps}.
\]
Hence, there exists a set $\tilde{K} \subseteq \T^d$ with $\nu (\T^d \setminus \tilde{K}) < 2 \sqrt{\eps}$ and an integer $M_0 \geq 1$ such that
\begin{equation}\label{eq:ExcludingSomeMoreBadPoints}
 \# \{ 0 \leq \ell \leq n-1 : S^\ell(x) \not\in K \} \leq 2 n \sqrt{\eps} \quad \forall x \in \tilde{K}, \, \forall n \geq M_0.
\end{equation}
Then define $K^{\prime} = K \cap \tilde{K}$ and note that $\nu (\T^d \setminus K^{\prime}) < 3 \sqrt{\eps}$.
We claim the following, assuming without loss of generality that $p < \infty$:
\bigskip
\\
\textbf{Key Claim:} \emph{There exists a non-negative $h \in L^p(\T^d; \mu)$ with 
\begin{equation}\label{eq:BoundOnLpNormsOfFunctionh}
     \| h \|_{L^p(\T^d; \mu)} \leq C(p) N (1 + \| g \|_{L^p(\T^d; \mu)}) 
\end{equation} 
such that 
\begin{align}
\begin{split}\label{eq:BoundFromMainClaim}
 \lim_{n \to \infty} \frac{1}{n} [- \log \Leb^d(\xi_n(x))] &\geq (1 - 2 \sqrt{\eps}) N \left( \SumLya(x) - \eps \right) - C(d) N\sqrt{\eps} \\
 &\quad - C(d, \mu) \eps^{\frac{p-1}{2(p+1)}} \lim_{n \to \infty} \fint_{\xi_n(x)} h(z) \, d \Leb^d(z) \quad \forall x \in K^{\prime}.
 \end{split}
\end{align}}
We estimate the integral over $\T^d$ with respect to $d \nu(x)$ of the last addend in \eqref{eq:BoundFromMainClaim} using Fatou's lemma, summing over the elements of $\xi_n$ and using $\nu \leq C(T,\mu) \Leb^d$ and $\Leb^d \leq C(T,\mu) \mu$:
\begin{align*}
 \int_{\T^d} \lim_{n \to \infty} \fint_{\xi_n(x)} h(z) \, d \Leb^d(z) \, d \nu(x) &\leq \liminf_{n \to \infty} \int_{\T^d} \fint_{\xi_n(x)} h(z) \, d \Leb^d(z) \, d \nu(x) \\
 &= \liminf_{n \to \infty} \sum_{A \in \xi_n} \frac{\nu(A)}{\Leb^d(A)} \int_A h(z) \, d \Leb^d(z) \leq C(T, \mu) \| h \|_{L^1(\T^d; \mu)}.
\end{align*}
Integrating \eqref{eq:BoundFromMainClaim} over $K^{\prime}$ and using the calculations above, we find
\begin{align*}
 \int_{K^{\prime}} \lim_{n \to \infty} \frac{1}{n} [- \log \Leb^d (\xi_n(x))] \, d \nu(x) &\geq (1 - 2 \sqrt{\eps}) N \left( \int_{K^\prime} \SumLya(x) \, d \nu(x) - \eps \right) \\
 &\qquad - C(d, T, \mu) \left( N + \| h \|_{L^1(\T^d; \mu)} \right) \eps^{\frac{p-1}{2(p+1)}}.
\end{align*}
By Equations~\eqref{eq:ApplicationOfSMB} and \eqref{eq:BoundOnLpNormsOfFunctionh}, 
\begin{equation}
 h_{\nu}(T) \geq (1 - 2 \sqrt{\eps}) \int_{K^{\prime}} \SumLya(x) \, d \nu(x) - \eps - C(d, p, T, \mu) \left( 1 + \| g \|_{L^p(\T^d; \mu)}\right) \eps^{\frac{p-1}{2(p+1)}}.
\end{equation}
Since $\eps > 0$ is arbitrary and using $\lambda^+(x) \leq C(d) g^\star(x)$, we have proved \eqref{eq:PesinForPartsOfTheMeasure}.

\subsection{Proof of Key Claim}\label{subsec:ProofOfKeyClaim}
Set $r = 10^{-2}$ so that $r$ is less than one tenth of the injectivity radius of $\T^d$.
For any $x \in K$, we define 
\begin{equation}\label{eq:BallsOfUnstableAndStableAndDiscs}
 \begin{split}
  E^{0}_r(x) &= \{ y \in E^{0}(x) : |y| \leq r \}; \\
  E^{u}_r(x) &= \{ y \in E^{u}(x) : |y| \leq r \}; \\
  D_r(x) &= \{ x + y_1 + y_2 : y_1 \in E^{0}_r(x), y_2 \in E^{u}_r(x) \}.
 \end{split}
 \end{equation}
For each $x \in K$, there exists $c_x$ such that
\begin{equation}\label{eq:Disintegration}
 \int_{D_r(x)} f(z) \, d \Leb^d(z) = c_x \int_{E^{0}_r(x)} \int_{x + y + E^{u}_r(x)} f(z) \, d \Haus^j(z) d \Haus^{d-j}(y),
\end{equation}
for every non-negative Borel function $f:D_r(x)\to \mathbb{R}$.
Due to \eqref{eq:NeverTooAligned}, we have $0 < \inf_{x \in K} c_x \leq \sup_{x \in K} c_x < \infty$. 
Equation~\eqref{eq:Disintegration} applied to $f = \mathbbm{1}_{\xi_n(x)}$ gives
\begin{equation}
 \Leb^d(\xi_n(x)) = c_x \int_{E_r^{0}(x)} \Haus^j (\xi_n(x) \cap (x + y + E^{u}_r(x)) ) \, d \Haus^{d-j}(y)
\end{equation}
where we used $\xi_n(x) \subseteq \zeta(x) \subseteq x + E^{0}_r(x) + E^{u}_r(x)$, see \eqref{eq:InclusionInDecomposition}.

\medskip
Recall that $\eta$ denotes the partition obtained from Lemma~\ref{lemma:ApproxPartitionAndBound}, applied to the measure-preserving system $(\T^d,\Borel,\mu,S)$. In particular, for every $A\in\eta$ there exists a map $\Psi_A \in C^{1,\theta}(\overline{B_A};\T^d)$
such that $A\subset B_A$ and $\Psi_A=S$ on $A$.
For every $k \geq 1$, we consider an atom of the refined partition $\eta_k := \bigvee_{\ell=0}^{k} S^{-\ell}\eta$.
Such an atom can be written, up to null sets, as
\begin{equation}
    E = \bigcap_{\ell=0}^{k} S^{-\ell} A_\ell,
    \quad 
    \text{for some $A_\ell\in\eta$.}
\end{equation}
We then define
\begin{equation}
    \Psi_{k,E} :=
    \Psi_{A_{k-1}} \circ \cdots \circ \Psi_{A_1} \circ \Psi_{A_0}
    \colon U_{k,E}\subseteq \T^d \to \T^d,
\end{equation}
where $U_{k,E}$ is an open set containing $E$, chosen so that the above composition is well defined. With this definition, $S^k = \Psi_{k,E}$ on $E$.
Let 
\[
 D \coloneqq \sup \left\{ \Haus^j(\mathcal{S}) : \begin{array}{l} \text{$\mathcal{S}$ is a $(E^0(w), E^{u}(w))$-graph with dispersion $\leq c$} \\\text{contained in $B_{{2 \rho_2(w)}}(w)$ for some $w \in K$} \end{array} \right\} < \infty.
\]
To estimate $\Haus^j (\xi_n(x) \cap (x + y + E^{u}_r(x)) )$ for all $y \in E^0_r(x)$, we will rely on the following lemma (recall that $\mathrm{Tan}_z M$ denotes the tangent space of $M$ at $z$):

\begin{lemma}\label{lemma:UsefulGraphLemma}
  If $x \in K^\prime$ and $x \in E \in \eta_n$, $S^n(x) \in K$ and $y \in E^0_{r}(x)$ then:
  \begin{enumerate}
      \item if $\xi_n(x) \cap (x + y + E^{u}_{r}(x))$ is not empty then $\Psi_{n, E}(\xi_n(x) \cap (x + y + E^{u}_{r}(x)))$ is contained in a $(E^{0}(S^n(x)), E^{u}(S^n(x)))$-graph with dispersion $\leq c$; \label{item:UsefulGraphLemmaPointOne}
      \item for $\Haus^j$-a.e. $z \in \xi_n(x) \cap (x + y + E^{u}_{r}(x))$ it holds that $\mathrm{Tan}_{\Psi_{n, E}(z)} \Big( \Psi_{n, E} (U_{n, E} \cap (x + y + E^{u}_{r}(x))) \Big)$ is a $(E^{0}(S^n(x)), E^{u}(S^n(x)))$-graph with dispersion $\leq c$.\label{item:UsefulGraphLemmaPointTwo}
  \end{enumerate}
\end{lemma}
This lemma is a refinement of \cite[Lemma 4]{RM81} suitable for our low-regularity setting. We give a proof at the very end of this section.
Let $x \in K^\prime$ and $n \geq M_0$ such that $S^n(x) \in K$ and set $E = \eta_n(x)$.
By Lemma~\ref{lemma:UsefulGraphLemma}, $S^n(\xi_n(x) \cap (x + y + E^{u}_r(x)))$ is contained in a $(E^0(S^n(x)), E^{u}(S^n(x)))$-graph with dispersion $\leq c$. Moreover,
\[
 S^n(\xi_n(x) \cap (x + y + E^{u}_r(x))) \subseteq S^n(\xi_n(x)) \subseteq \xi(S^n(x)) \subseteq B_{2 \rho_2(S^n(x))}(S^n(x)). 
\]
Thus, by definition of $D$, we get 
\begin{equation}\label{eq:BoundOnImageOfSurface}
\Haus^{j} \Big( \Psi_{n,E}(\xi_n(x) \cap (x + y + E^{u}_r(x))) \Big) \leq D. 
\end{equation}
In addition, 
\begin{equation}\label{eq:InteralFormulaHausdorffSurface}
 \Haus^j \Big( \Psi_{n,E}(\xi_n(x) \cap (x + y + E^{u}_r(x))) \Big) = \int_{\xi_n(x) \cap (x + y + E^{u}_r(x))} \big| \det \nabla \Psi_{n,E} (z) |_{\mathrm{Tan}_z \Lambda_n(y)} \big| \, d \Haus^j(z)
\end{equation}
with $\Lambda_n(y) = x + y + E^{u}_r(x)$.
With $\Gamma_\ell = \mathrm{Tan}_{\Psi_{\ell, \eta_\ell(x)}(z)} \Big(\Psi_{\ell, \eta_\ell(x)}(\Lambda_n(y) \cap U_{\ell, \eta_\ell(x)}) \Big)$, we have 
\begin{equation}\label{eq:GradientOfPsiAsSumofS}
 \log | \det \nabla \Psi_{n, E} (z) |_{\mathrm{Tan}_z \Lambda_n(y)} | = \sum_{\ell = 0}^{n-1} \log |\det \nabla \Psi_{A_\ell}(\Psi_{\ell, \eta_\ell(x)}(z))|_{\Gamma_\ell} | = \sum_{\ell = 0}^{n-1} \log |\det \apD S(S^\ell(z))|_{\Gamma_\ell} |.
\end{equation}
Let $I_n(x) = \{ 0 \leq \ell \leq n-1 : S^\ell(x) \in K \}$ and split the sum in two parts; one with indices $\ell \in I_n(x)$, the other with $\ell \not \in I_n(x)$. 
For the indices $\ell \in I_n(x)$, we have, by Equation~\eqref{eq:AboutDeterminantsSmallPerturbations} and Point~\ref{item:UsefulGraphLemmaPointTwo} of Lemma~\ref{lemma:UsefulGraphLemma}.
\begin{align*}
 \log |\det \apD S(S^\ell(z))|_{\Gamma_\ell} | \geq \log |\det \apD S(S^\ell(x))|_{E^{u}(S^\ell(x))} | - C \eps.
\end{align*}
For the indices $\ell \not \in I_n(x)$, due to \eqref{eq:LowerBoundOnSingularValues}, we have
\begin{equation}
 \log |\det \apD S (S^\ell(z))|_{\Gamma_\ell} | \geq - C(d,\mu) (1 + \overline{g}(S^\ell(z))) 
\end{equation}
Thus,
\begin{equation}\label{eq:BoundOnTheFullSumSimpleNot}
\begin{split}
 \sum_{\ell = 0}^{n-1} \log |\det \apD S (S^\ell(z))|_{\Gamma_\ell} | &\geq \sum_{\ell \in I_n(x)} \log |\det \apD S (S^\ell(x))|_{E^{u}(S^\ell(x))} | - C n \eps \\
 &\quad - C(d,\mu) \sum_{\ell \not\in I_n(x)} (1 + 3 \overline{g}(S^\ell(z))).
\end{split}
\end{equation}
For the first term on the right-hand side, we use \eqref{eq:BoundFromBelowOnDeterminant} and the fact that $k$, $\lambda_i$ and $m_i$ are $S$-invariant:
\begin{align*}
    \sum_{\ell \in I_n(x)} \log |\det \apD S (S^\ell(x))|_{E^{u}(S^\ell(x))} | &\geq N \sum_{\ell \in I_n(x)} \left( \SumLya(S^\ell(x)) - \eps \right) \\
    &\geq (1 - 2 \sqrt{\eps}) n N  \SumLya(x) - n N \eps.
\end{align*}
Letting $q = \frac{1 + p}{2} \in (1,p)$ and using H\"older's inequality to estimate the last addend of \eqref{eq:BoundOnTheFullSumSimpleNot} gives
\begin{align*}
 \sum_{\ell \not\in I_n(x)} (1 + 3 \overline{g}(S^\ell(z)) ) &\leq C \left[ (n - \#I_n(x)) + (n - \#I_n(x))^{1 / q^{\prime}} \left( \sum_{\ell \not\in I_n(x)} |\overline{g}(S^\ell(z))|^q \right)^{1 / q} \right].
\end{align*}
Thus, by defining $h$ as the $1/q$-power of the maximal ergodic function of $|\overline{g}|^q$ with respect to $S$, i.e.
\[
 h(x) = \left( \sup_{n \geq 1} \frac{1}{n} \sum_{\ell = 0}^{n-1} |\overline{g}(S^\ell(x))|^q \right)^{1/q}
\]
and noting that $\| h \|_{L^p(\T^d; \mu)} = \| h^q \|_{L^{p/q}(\T^d; \mu)}^{1/q} \leq C(p) \| \overline{g} \|_{L^{p}(\T^d; \mu)} \leq C(p) N (1 + \| g \|_{L^p(\T^d; \mu)})$, Equations~\eqref{eq:ExcludingSomeMoreBadPoints} and \eqref{eq:BoundOnTheFullSumSimpleNot} yield
\begin{equation}\label{eq:LowerBoundOnTheSumOfS}
 \sum_{\ell = 0}^{n-1} \log |\det \apD S (S^\ell(z))|_{\Gamma_\ell} | \geq (1 - 2 \sqrt{\eps}) n N \SumLya(x) - C(d) n N \sqrt{\eps} - C(d,\mu) \eps^{\frac{1}{2 q^{\prime}}} n h(z)
\end{equation}

By \eqref{eq:Disintegration}, \eqref{eq:BoundOnImageOfSurface} and \eqref{eq:InteralFormulaHausdorffSurface}, we have (the variables of integration are $y \in E^0_r(x)$ and $z \in x + y + E^{u}_r(x)$ and integration is  with respect to $\Leb^d$)
\begin{equation}
    \int_{\xi_n(x)} |\det \nabla \Psi_{n,E}(z)|_{\mathrm{Tan}_z \Lambda_n(y)} | \, d \Leb^d (y,z) \leq c_x D \Haus^{d-j}(E^0_r(x)).
\end{equation}
Taking the average and applying Jensen's inequality,
\begin{equation}
    \fint_{\xi_n(x)} \log |\det \nabla \Psi_{n,E}(z)|_{\mathrm{Tan}_z \Lambda_n(y)} | \, d \Leb^d (y,z) \leq \log \left( \frac{c_x D \Haus^{d-j}(E^0_r(x))}{\Leb^d(\xi_n(x))} \right).
\end{equation}
Since $\log | \det \nabla \Psi_{n, E} (z) |_{\mathrm{Tan}_z \Lambda_n(y)} | = \sum_{\ell = 0}^{n-1} \log |\det \apD S(S^\ell(z))|_{\Gamma_\ell} |$ by \eqref{eq:GradientOfPsiAsSumofS} and using \eqref{eq:LowerBoundOnTheSumOfS}, we deduce
\begin{equation}
    (1 - 2 \sqrt{\eps}) n N \SumLya(x) - C(d) n N \sqrt{\eps} - C(d,\mu) \eps^{\frac{1}{2 q^{\prime}}} n \fint_{\xi_n(x)} h \, d \Leb^d \leq \log( c_x D \Haus^{d-j}(E^0_r(x)) ) - \log(\Leb^d(\xi_n(x))).
\end{equation}

Dividing by $n$ and passing to the limit\footnote{This is possible because for $\mu$-a.e. $x \in \tilde{K}$, there exists a sequence $\{  n_j \}_{j = 1}^\infty$ such that $S^{n_j}(x) \in K$.} as $n \to \infty$ gives (using $q = \frac{1+p}{2}$)
\begin{equation*}
 (1 - 2 \sqrt{\eps}) N \SumLya(x) - C(d) N \sqrt{\eps} - C(d, \mu) \eps^{\frac{p-1}{2(1+p)}} \lim_{n \to \infty} \fint_{\xi_n(x)} h(z) \, d \Leb^d(z) \leq \lim_{n \to \infty} \frac{1}{n} \left[ - \log \Leb^d(\xi_n(x)) \right].
\end{equation*}
The convergence of $\fint_{\xi_n(x)} h \, d \Leb^d$ is a technical point and follows from the martingale convergence theorem \cite[Theorem 4.2.11]{RD19}.

\subsection{Proof of Lemma~\ref{lemma:UsefulGraphLemma}}\label{subsec:ProofOfGraphLemma}
 The proof is based on the following claim which we use inductively.
 \\
 \emph{\textbf{Claim:} Let $k > 0$, $E \in \eta_k$ and $x \in K \cap E$ with $\tau(x) = k$. If $\Psi_{k,E}(x) \in K$ and $\mathcal{S} \subseteq \xi_k(x)$ is contained in a $(E^0(x), E^{u}(x))$-graph with dispersion $\leq c$, then $\Psi_{k,E}(\mathcal{S})$ is contained in a $(E^0(S^k(x)), E^{u}(S^k(x)))$-graph with dispersion $\leq c$.}
 \\
 If $n = 0$, then the conclusions of the lemma are trivial. If $n > 0$, then define $m = \max \{ 0 \leq j < n : S^j(x) \in K \}$.
 We write $E = S^{-m} E_1 \cap E_2$ with $E_1 \in \eta_{n-m}$ and $E_2 \in \eta_m$.
\\
 \textbf{Proof of \ref{item:UsefulGraphLemmaPointOne}: }
 By induction, we may assume $\Psi_{m,E_2}(\xi_m(x) \cap (x + y + E^{u}(x)))$ is contained in a $(E^0(S^m(x)) , E^{u}(S^m(x)))$-graph with dispersion $\leq c$.
 Note that $\tau(\Psi_{m,E_2}(x)) = n-m$ and 
 \begin{equation}\label{eq:CompositionOfApproxMaps}
     \Psi_{n, E}(\xi_n(x) \cap (x + y + E^{u}(x))) = \Psi_{n-m, E_1} ( \Psi_{m, E_2} (\xi_n(x) \cap (x + y + E^{u}(x))) ).
 \end{equation}
 Moreover, 
 \begin{equation}
     \Psi_{m, E_2} (\xi_n(x) \cap (x + y + E^{u}(x))) \subseteq \Psi_{m, E_2} (\xi_n(x)) = S^m (\xi_n(x)) \subseteq \xi_{n-m}(S^m(x)).
 \end{equation}
 Thus, by the claim and \eqref{eq:CompositionOfApproxMaps}, $\Psi_{n, E}(\xi_n(x) \cap (x + y + E^{u}(x)))$ is contained in a $(E^0(\Psi_{n, E}(x)),E^{u}(\Psi_{n, E}(x)))$-graph with dispersion $\leq c$.
 \\
 \textbf{Proof of \ref{item:UsefulGraphLemmaPointTwo}: } 
 This is a consequence of \ref{item:UsefulGraphLemmaPointOne} and the following contradiction argument: Assume $\mathrm{Tan}_{\Psi_{n, E}(z)} \Big( \Psi_{n, E} (U_{n, E} \cap (x + y + E^{u}(x))) \Big)$ is not an $(E^{0}(S^n(x)), E^{u}(S^n(x)))$-graph with dispersion $\leq c$. Then, nowhere locally close to $\Psi_{n, E}(z)$ can $\Psi_{n, E} (U_{n, E} \cap (x + y + E^{u}(x)))$ be a $(E^{0}(S^n(x)), E^{u}(S^n(x)))$-graph with dispersion $\leq c$. But then, up to assuming that $z$ is a point of full $\Haus^j$-density with respect to $\xi_n(x) \cap (x + y + E^{u}(x))$, we deduce that $\Psi_{n, E}(\xi_n(x) \cap (x + y + E^{u}(x)))$ cannot be contained in a $(E^{0}(S^n(x)), E^{u}(S^n(x)))$-graph with dispersion $\leq c$, a contradiction.
 \begin{proof}[Proof of Claim]
     We will use the following lemma.
     \begin{lemma}[{\cite[Lemma 3]{RM81} \& \cite{RM83}}]\label{lemma:AboutImagesOfGraphsWithDispersion}
 Given $\lambda > \beta > 1$, $\alpha > 0$ and $c > 0$, then for every $\delta > 0$ satisfying
 \begin{align}
  &0 < \delta < \frac{\lambda}{\alpha(1+c)} \label{eq:FirstAssumtionOnDeltaInDispersionLemma} \\
  &0 < \delta < (\lambda - \beta) \frac{c}{\alpha(1+c)^2} \label{eq:SecondAssumtionOnDeltaInDispersionLemma}
 \end{align}
 the following property holds.
 If $\R^d = U \oplus W$ with $\gamma(U, W) \leq \alpha$ and $F$ is $C^1$-embedding of a ball $B_r(0) \subset \R^d$ into $\R^d$ satisfying
 \begin{enumerate}
  \item $\nabla F(0)$ defines an isomorphism from $\R^d$ to $\R^d$ and $\gamma((\nabla F(0))U, (\nabla F(0))W) \leq \alpha$; \label{item:AboutImagesOfGraphsWithDispersionOne}
  \item $| \nabla F(x) - \nabla F(0) | \leq \delta$ for all $x \in B_r(0)$; \label{item:AboutImagesOfGraphsWithDispersionTwo}
  \item $| \nabla F(0)w | \geq \lambda | w |$ for all $w \in W$; \label{item:AboutImagesOfGraphsWithDispersionThree}
  \item $| \nabla F(0) |_{U} | \leq \beta$. \label{item:AboutImagesOfGraphsWithDispersionFour}
 \end{enumerate}
 Then for every $(U, W)$-graph $\mathcal{S}$ with dispersion $\leq c$ contained in the ball $B_r(0)$, its image $F(\mathcal{S})$ is a $( \nabla F(0) U, \nabla F(0) W)$-graph with dispersion $\leq c$.
\end{lemma}
 Let $\alpha = \sup_{x \in K} (\gamma(E^0(x), E^{u}(x)))$. Let $\beta$ and $\lambda$ be the constants coming from Equations~\eqref{eq:DefOfLambda} and \eqref{eq:DefOfBeta}. 
 Recall that $\delta$, defined in Step 3 of the proof of Theorem~\ref{thm:PesinGeneral}, satisfies \eqref{eq:FirstAssumtionOnDeltaInDispersionLemma} and \eqref{eq:SecondAssumtionOnDeltaInDispersionLemma}. In particular, \eqref{eq:FirstAssumtionOnDeltaInDispersionLemma} and \eqref{eq:SecondAssumtionOnDeltaInDispersionLemma} also hold with $\beta,\lambda$ replaced by $\beta^k, \lambda^k$.
Point~\ref{item:AboutImagesOfGraphsWithDispersionOne} is satisfied since $\Psi_{k, E}(x) \in K$ and
\begin{equation}
 \nabla \Psi_{k,E}(x) E^{u}(x) = E^{u} (\Psi_{k,E}(x)), \quad \nabla \Psi_{k,E}(x) E^{0}(x) = E^{0} (\Psi_{k,E}(x))
\end{equation}
which holds due to \eqref{eq:Covariance}.
 By \eqref{eq:GlobalyHolderOnLevelSet} and \eqref{eq:GlobalyHolderTwoOnLevelSet},
 \begin{equation}
     |\nabla \Psi_{k, E}(y) - \nabla \Psi_{k,E}(z)| \leq \e^{C L N k} \metric (y,z)^{\theta} \quad \forall y,z \in \overline{\xi_k(x)},
 \end{equation}
  \begin{equation}
     |\Psi_{k, E}(y) - \Psi_{k, E}(z) -\nabla \Psi_{k,E}(z)(y-z)| \leq \e^{C L N k} \metric (y,z)^{1+\theta} \quad \forall y,z \in \overline{\xi_k(x)},
 \end{equation}
 Extend $\Psi_{k,E}$ from $\overline{\xi_k(x)}$ to $B_{2 \rho_2(x)}(x)$ (using Whitney extensions \cite[Chapter VI, Theorem 4]{EMS71} and choosing $C_0(d,\theta,\mu)$ sufficiently large in \eqref{eq:DefinitionOfRhoTwo}) so that
  \begin{equation}\label{eq:HolderBoundOnExtentionFromkthPartition}
     |\nabla \Psi_{k, E}(y) - \nabla \Psi_{k,E}(z)| \leq C(d,\theta) \e^{C L N k} \metric (y,z)^{\theta} \leq \delta \quad \forall y,z \in B_{2 \rho_2(x)}(x).
 \end{equation}
Thus, Point~\ref{item:AboutImagesOfGraphsWithDispersionTwo} holds. Finally, Points~\ref{item:AboutImagesOfGraphsWithDispersionThree} and \ref{item:AboutImagesOfGraphsWithDispersionFour} hold with $\beta,\lambda$ replaced by $\beta^k, \lambda^k$ by Equations~\eqref{eq:DefOfLambda} and \eqref{eq:DefOfBeta}. 
We now show that $\Psi_{k,E}$ defined on $B_{2 \rho_2(x)}(x)$ is injective. It follows from \eqref{eq:HolderBoundOnExtentionFromkthPartition} that $\Psi_{k,E}$ can be written as
\begin{equation}
 \Psi_{k,E}(z) = \Psi_{k,E}(x) + \nabla \Psi_{k,E}(x)(z-x) + G_x(z)
\end{equation}
with $\| \nabla G_x \|_{L^{\infty}} \leq C(d,\theta) \e^{C L N k} \rho_2(x)^\theta$.
Since $| (\nabla \Psi_{k,E}(x))^{-1} |^{-1} \geq c(\mu) \e^{- C L N k}$ by \eqref{eq:LowerBoundOnSingularValues}, we deduce that
\begin{equation}
 \| \nabla G_x \|_{L^{\infty}} \leq \frac{1}{2} \Big| \big( \nabla \Psi_{k,E}(x) \big)^{-1} \Big|^{-1}
\end{equation}
by selecting $C_0(d,\theta,\mu)$ sufficiently large in \eqref{eq:DefinitionOfRhoTwo}.
 Since $\Psi_{k, E}(z)$ remains identical in $\overline{\xi_k(x)}$, $\Psi_{k, E}(\mathcal{S})$ remains unchanged.
By assumption, $\mathcal{S}$ is contained in a $(E^0(x), E^{u}(x))$-graph $\mathcal{S}^{\prime}$ with dispersion $\leq c$. Thus, by Lemma~\ref{lemma:AboutImagesOfGraphsWithDispersion}, $\Psi_{k, E}(\mathcal{S}^{\prime} \cap B_{2 \rho_2(x)}(x))$ is a $(E^0(\Psi_{k, E}(x)), E^{u}(\Psi_{k, E}(x)))$-graph with dispersion $\leq c$. This graph contains $\Psi_{k, E}(\mathcal{S})$.
 \end{proof}

\appendix
\section{Singular Maps: comparison}\label{appendix}
The authors of \cite{AKJMSFLFP86} consider a metric space $(M, \metric)$ which contains an open dense subset $V$ that is an open smooth finite-dimensional Riemannian manifold. Let $N \subseteq V$ be an open subset, $T \colon N \to V$ a differentiable map and $\mu$ an invariant Borel probability measure, i.e. $T_{\#} \mu = \mu$.
Further assumptions are made on $M$, $V$ and $N$ in \cite{AKJMSFLFP86} but we ignore them here for simplicity. The singularity set is then defined as $S = M \setminus N$, for which one assumes that $\mu(B_{\eps}(S)) \leq C \eps^{a}$ with $a > 0$. Growth assumptions on $\nabla T$ near the singularity set are imposed:
\begin{equation}\label{eq:AssumptionFirstOrderDerivatives}
  |\nabla T(x)| \leq C \metric(x, S)^{-q} \quad \forall x \in M \setminus S \quad \text{for some $q \geq 1$.}
\end{equation}
As a consequence, there exists a function $g \in \cap_{p \in [1,\infty)} L^p(M,\mu)$ such that $\metric(T(x), T(y)) \leq \e^{g(x)} \metric (x,y)$ and this is sufficient to prove Ruelle's inequality if $M = \T^d$ and $\mu \ll \Leb^d$, see \cite[Lemma 2.6 \& Theorem 5.2]{EBMCCJ25}.
To prove a lower bound on entropy and deduce Pesin's entropy formula, a growth assumption on second order derivatives of $T$ is imposed. To avoid compositions with exponential maps, we assume $M = \T^d$ for which the assumption in \cite{AKJMSFLFP86} reads as:
\begin{equation}\label{eq:AssumptionOnSecondOrderDerivatives}
    |\nabla^2 T (x)| \leq C \metric (x, S)^{-b} \quad \forall x \in \T^d \setminus S \quad \text{for some $b \geq 0$.}
\end{equation}
The results of \cite{AKJMSFLFP86} allow for domains with singularities which we do not consider here. When restricted to singular maps on smooth manifolds, our Assumption~\ref{assump:LusinLipPlusLusinHolder} significantly generalizes those of \cite{AKJMSFLFP86}, as the following result demonstrates for $M = \T^d$.
\begin{lemma}\label{lemma:OurAssumptionsAreAGeneralisation}
 Let $N \subseteq \T^d$ be open and $T \colon N \to \T^d$ be twice differentiable with $T_{\#} \mu = \mu$ for a Borel probability measure $\mu$. Let $S = M \setminus N$, assume $\mu(B_{\eps}(S)) \leq C \eps^{a}$ and 
 \eqref{eq:AssumptionFirstOrderDerivatives},
 \eqref{eq:AssumptionOnSecondOrderDerivatives}. Then there exists $g \in \cap_{p \in [1, \infty)} L^p(\T^d, \mu)$ such that
\begin{align}
     \metric(T(x), T(y)) &\leq \e^{g(x)} \metric (x,y) \label{eq:EqOurAssumptionsAreAGeneralisationPreviousWork} \\
     |\nabla T (x) - \nabla T (y)| &\leq \e^{g(x) + g(y)} \metric (x,y). \label{eq:EqOurAssumptionsAreAGeneralisation} \\
     \metric(T(y), T(x) + \apD T(x) (y-x) ) & \leq \e^{g(x) + g(y) } \metric (x,y)^2 \quad \text{if $\metric(x,y) < 1/2$}.
     \label{eq:EqOurAssumptionsAreAGeneralisationTwo}
 \end{align}
 for all $x, y \in M \setminus S, x \neq y$.
\end{lemma}

\begin{proof}
    Equation~\eqref{eq:EqOurAssumptionsAreAGeneralisationPreviousWork} follows from \cite[Lemma 2.6]{EBMCCJ25}.
    Define $U_0 = M$, $U_j = B_{2^{-j}}(S)$ for all $j \geq 1$. 
    Then
    \begin{equation}
        \mu(U_j) \leq C 2^{- ja}, \quad \| \nabla T \|_{L^{\infty}(M \setminus U_j)} \leq C 2^{jq}, \quad \| \nabla^2 T \|_{L^{\infty}(M \setminus U_j)} \leq C 2^{jb}.
    \end{equation}
    We define $g$ such that on each $U_j \setminus U_{j+1}$ it is determined by the maximum of $\log |\nabla T| + \log |\nabla^2 T|$:
    \begin{equation}
        g(x) = \log \Big( C(d) 2^{2(j+2)(b+q)} \Big) \quad \forall x \in U_j \setminus U_{j+1}.
    \end{equation}
    To prove \eqref{eq:EqOurAssumptionsAreAGeneralisation} and \eqref{eq:EqOurAssumptionsAreAGeneralisationTwo}, let $x,y \in M \setminus S$ and, up to permuting $x$ and $y$, assume $x \in U_j \setminus U_{j+1}$, $y \in M \setminus U_{j+1}$. Then by definition of $U_j$, $B_{2^{-(j+2)}}(x) \subseteq M \setminus U_{j+2}$.
    If $y \in B_{2^{-(j+2)}}(x)$, then
    \begin{equation}
        |\nabla T(x) - \nabla T(y)| \leq \| \nabla^2 T \|_{L^{\infty}(M \setminus U_{j+2})} \metric (x,y) \leq C 2^{(j+2)b} \metric (x,y) \leq \e^{g(x)} \metric(x,y).
    \end{equation}
    and
    \begin{equation}
        \metric( T(y) , T(x) + \apD T (x) (y-x) ) \leq \| \nabla^2 T \|_{L^{\infty}(M \setminus U_{j+2})} \metric (x,y)^2 \leq \e^{g(x)} \metric(x,y)^2.
    \end{equation}
    If $y \not\in B_{2^{-(j+2)}}(x)$, then
    \begin{equation}
        |\nabla T(x) - \nabla T(y)| \leq |\nabla T(x)| + |\nabla T(y)| \leq C 2^{(j+2)q} \leq \e^{g(x)} \metric(x,y).
    \end{equation}
    and if $\metric(x,y) < 1/2$,
    \begin{equation}
        \metric( T(y) , T(x) + \apD T (x) (y-x) ) \leq d \leq C(d) 2^{2(j+2)q} \metric(x,y)^2 \leq \e^{g(x)} \metric(x,y)^2.
    \end{equation}
    
    Finally, $g \in L^p(\T^d, \mu)$ for all $p \in [1,\infty)$ because
    \begin{align*}
        \int_{\T^d} |g(x)|^p \, d \mu(x) &= \sum_{j = 0}^{\infty} \int_{U_j \setminus U_{j+1}} |g(x)|^p \, d \mu(x) \leq \sum_{j = 0}^{\infty} \mu(U_j) \log \Big( C(d) 2^{2 (j+2)(b+q)} \Big)^p \\
        &\leq C \sum_{j = 0}^{\infty} 2^{- j a} \Big( \log(C(d)) + 2(j+2)(b+q) \log(2) \Big)^p < \infty.
    \end{align*}
\end{proof}

\bibliographystyle{plain}
\bibliography{biblio}
 
\end{document}